\documentclass[reqno]{amsart}

\usepackage{lipsum} 
\usepackage{etoolbox}
\patchcmd{\subsection}{\bfseries}{\itshape}{}{}
\patchcmd{\subsection}{-.5em}{.5em}{}{}

\usepackage{enumitem}
\usepackage{amsmath}
\usepackage[lite]{amsrefs}

\usepackage{amssymb}

\usepackage[all,cmtip]{xy}

\allowdisplaybreaks[4]

\newcommand{\R}{\mathbb{R}}

\renewcommand{\epsilon}{\varepsilon}

\DeclareMathOperator\supp{supp}

\numberwithin{equation}{section} 

\newtheorem{thm}{Theorem}[section]

\newtheorem{lem}[thm]{Lemma}
\newtheorem{prop}[thm]{Proposition}

\theoremstyle{definition}

\begin{document}
\title[Ring blow-up for NLS]{Construction of ring blow-up solutions for radial nonlinear Schr\"odinger equation in dimension $3$}\def\rightmark{RING BLOW UP SOLUTIONS TO NLS}

\author{Yuanyuan ZHAO}

\date{}

\begin{abstract}
In this paper, we study a nonlinear Schrödinger equation with double power nonlinearity $i\partial_t u=-\Delta u-|u|^4u-|u|^2u $ in dimension $N=3$ and construct a radial solution that blows up at exactly $m$ given rings according to the log-log law.
\end{abstract}

\maketitle

\section{Introduction}
\subsection{Setting of the problem}
We consider a nonlinear Schrödinger equation with a double power nonlinearity:
\begin{equation}\label{eq1.1}
\begin{cases}
i\partial_t u=-\Delta u-|u|^4u-|u|^2u, \\
u(0)=u_0\in H^1_{\mathrm{rad}}(\R^3)).
\end{cases}
\end{equation}

The Cauchy problem \eqref{eq1.1} is locally well-posed in
$H^1(\mathbb R^3)$ (see Section 4.5 of \cite{NLSbook} and Proposition 3.2 of \cite{TVZ}). For each
$u_0\in H^1_{\mathrm{rad}}(\mathbb R^3)$, we denote by
$u\in C([0,T^+),H^1_{\mathrm{rad}}(\R^3))$ the corresponding
solution with maximal forward existence time $T^+=T^+(u_0)$.


Writing $r=|x|$, we obtain

\begin{equation}\label{eq1.2}
i\partial_t u=-\partial_r^2 u-\frac{2}{r}\partial_r u-|u|^4u-|u|^2u.
\end{equation}

The quintic nonlinearity is energy-critical in three dimensions.
We are interested in radial solutions that concentrate simultaneously
on $m$ concentric spheres of distinct positive radii.
Near each sphere, the curvature term and the cubic nonlinearity
are lower order under the rescaling in the radial variable.
The resulting leading-order equation is the one-dimensional
mass-critical quintic NLS:

\begin{equation}\label{eq1.3}
i\partial_t u=-\partial_y^2 u-|u|^4u.
\end{equation}

By \cite{LWP-NLS}, \eqref{eq1.3} is locally well-posed in $H^1$. It admits the following conservation laws in $H^1$:
\begin{itemize}
\item Mass: $M(u(t))=\int |u(t)|^2= M(u(0))$;
\item Energy: $E(u(t))=\frac{1}{2}\int |\nabla u(t)|^2-\frac{1}{6}\int|u(t)|^6=E(u(0))$;
\item Momentum: $P(u(t))=\Im(\int \nabla u(t)\bar u(t))=P(u(0))$,
\end{itemize}
and the following symmetries:
\begin{itemize}
\item Space-time translation invariance: if $u(t,y)$ solves \eqref{eq1.3}, then so does $u(t+t_0,y+y_0)$, $\forall (t_0,y_0)\in \R \times \R$;
\item Phase invariance: if $u(t,y)$ solves \eqref{eq1.3}, then so does $u(t,y)e^{i\gamma}$, $\forall \gamma\in\R$;
\item Galilean invariance: if $u(t,y)$ solves \eqref{eq1.3}, then so does $u(t,y-\beta t)e^{i\frac{\beta}{2}\cdot(y-\frac{\beta}{2}t)}$, $\forall \beta\in\R$;
\item Scaling invariance: if $u(t,y)$ solves \eqref{eq1.3}, then so does $u_\lambda(t,y)=\frac{1}{\lambda^{\frac{1}{2}}}u(\frac{t}{\lambda^2},\frac{y}{\lambda})$, $\forall \lambda>0$.
\end{itemize}
Moreover, \eqref{eq1.3} also admits another symmetry in $\Sigma\triangleq H^1\cap \{yu\in L^2\}$:
\begin{itemize}
\item Pseudo-conformal transformation: if $u(t,y)$ solves \eqref{eq1.3}, then so does $\frac{1}{t^{\frac{1}{2}}}\bar{u}(\frac{1}{t},\frac{y}{t})e^{i\frac{|y|^2}{4t}}$,
\end{itemize}
which yields the classical virial identity (see \cite{FV}): for any initial data $u_0\in\Sigma$, the corresponding solution $u(t)$ to \eqref{eq1.3} satisfies
\begin{equation}\label{eqa1.4}
\dfrac{d^2}{dt^2}\int |y|^2|u(t,y)|^2=4\dfrac{d}{dt}\Im \left(\int y \nabla u \bar u\right)=16 E(u_0),
\end{equation}
and \eqref{eqa1.4} immediately implies the existence of blow up solution. In fact if $u_0\in \Sigma$ and $E(u_0)<0$, since $\int |y|^2|u(t,y)|^2$ is always positive, $u$ cannot exist for the whole time.

In addition, the so-called ground state $Q$ plays a fundamental role in the study of \eqref{eq1.3}, which is actually the unique positive radial solution to 
$$-\Delta Q+Q=|Q|^{\frac{4}{N}}Q,\quad Q\in H^1(\R^N).$$
 $Q$ admits the explicit expression $Q(y)=\left(\frac{3}{\cosh^2 2y}\right)^{\frac{1}{4}}$ in dimension $N=1$ and is smooth enough and decays exponentially in dimension $N=1,2$. 

The mass of the ground state $M(Q)$ is the threshold for blow-up:
solutions of \eqref{eq1.3} with mass smaller than $M(Q)$ are global \cite{MB2},
and the pseudo-conformal transform of $e^{it}Q$ attains the threshold.
Merle \cite{MB} classified the finite-time blow-up solutions of this
mass up to the symmetries of the equation.

For mass slightly above $M(Q)$, Perelman \cite{Perelman2001}
established the log-log blow-up law in one dimension.
Merle and Raphael developed the theory of this regime, including
its stability in $H^1$ in a series of works
\cites{Upper,M2,MR2005,Lower,Stability,MRProfiles}.
In particular, data with zero momentum, negative energy, and mass
$M(Q)<M(u_0)<M(Q)+\alpha^*$, where $\alpha^*>0$ sufficiently small,
give rise to solutions that blow up in finite time $T$.
There are parameters $\lambda(t)>0$, $y(t)$ and $\gamma(t)$
such that
\begin{equation}\label{eqb1.6}
     u(t,y)=\frac{e^{i\gamma(t)}}{\lambda(t)^{1/2}}
 Q\!\left(\frac{y-y(t)}{\lambda(t)}\right)+\widetilde u(t,y),
 \quad
 \lambda(t)\|\nabla\widetilde u(t)\|_{L^2}\to 0\text{ as } t\to T.
\end{equation}

And the blow up rate obeys the log-log law:
$$\lim_{t\to T}\dfrac{\|\nabla u(t)\|_{L^2}}{\|\nabla Q\|_{L^2}}\left(\dfrac{T-t}{\ln|\ln(T-t)|}\right)^{\frac{1}{2}}=\dfrac{1}{\sqrt{2\pi}}.$$

In physical space, the center $y(t)$ also converges to a point $y^*\in\mathbb R$ as $t\to T$ \cite{MRProfiles}. Thus the rescaled ground
state concentrates at $y^*$. This leads to the question of how much
regularity the solution retains at a fixed positive distance from $y^*$
as $t\to T$.

For math-critical NLS in dimensions $N=1,2$, let $y^*$ be the blow up point and set $\Omega_R=\{y\in\mathbb R^N:|y-y^*|>R\}$ for each $R>0$.
Then for $H^1$ data in the log-log regime described
above (with the ground state in the corresponding dimension), the work of
Raphael \cite{RaphaelSphere2006} in $N=1$ and of Holmer and Roudenko
\cite{HolmerRoudenkoCircle} in $N=2$ gives a uniform $H^{1/2}(\Omega_R)$
bound up to time $T$. For smoother $H^k$ data, $k\geq3$ an integer,
Raphael and Szeftel \cite{Ring} in $N=1$ and Zwiers \cite{Zwiers2011}
in $N=2$ obtained exterior bounds in $H^{(k-1)/2}(\Omega_R)$.
Holmer and Roudenko \cite{HolmerRoudenkoSphere} subsequently proved
that the full energy regularity persists in both dimensions:
$$
 \sup_{0\leq t<T}\|u(t)\|_{H^1(\Omega_R)}<\infty,
 \quad\text{for every }R>0.
$$

Exterior regularity also plays an important role in standing ring blow-up for the quintic NLS. Raphael \cite{RaphaelSphere2006} constructed radial
solutions in two dimensions that concentrate on a circle of positive
radius. Raphael and Szeftel \cite{Ring} constructed standing rings in
higher dimensions, with the one-dimensional log-log dynamics in the
direction normal to the ring. In three dimensions their construction
holds on an open subset of $H^3_{\mathrm{rad}}(\R^3)$.
Holmer and Roudenko \cite{HolmerRoudenkoSphere} obtained single-sphere
blow-up for an open set of data in $H^1_{\mathrm{rad}}(\R^3)$.

For several separated bubbles, the region outside one core includes
the neighborhoods of the others. To localize the evolution near each
core, one therefore needs estimates in the regions between the
cores. Fan \cite{Fan} obtained such estimates for smooth data and
constructed solutions of the mass-critical NLS in dimensions one and two
that blow up at exactly $m$ prescribed points. Each core follows the
single-bubble log-log law. A topological argument selects the initial
scales and centers so that all cores concentrate at the same time
and their centers converge to the prescribed points.

\subsection{Statement of the main result}

We now return to the three-dimensional equation \eqref{eq1.1} and prescribe
its blow-up set in the radial variable. Given distinct radii $x_{1,\infty},\ldots,x_{m,\infty}>0$, We construct a radial solution that blows up simultaneously at a finite
time $T$ on exactly the $m$ rings $\{|x|=x_{j,\infty}\}$,
$1\leq j\leq m$. Near each ring, the radial profile concentrates
according to the one-dimensional log-log law. More precisely, we have
the following theorem.

\begin{thm}\label{thm1.1}
Given $m\in \mathbb{N}$ and $m$ different positive numbers $x_{1,\infty},\cdots,x_{m,\infty}$ in $\R$, there exists a radial solution to \eqref{eq1.1} of the form
\begin{equation}
u(t,r)=\sum_{j=1}^m \frac{1}{\lambda_j^{\frac{1}{2}}(t)}Q(\frac{r-x_{j,\infty}}{\lambda_j(t)})e^{-i\gamma_j(t)}+\widetilde u(t,r)
\end{equation}
such that $u$ blows up in finite time $T$ and 
\begin{equation}\label{eq1.8}
\frac{1}{\lambda_j(t)}\sim \sqrt{\frac{\ln|\ln(T-t)|}{T-t}},\quad\lambda_j\|\widetilde u\|_{H^1}\to 0\text{ as }t\to T,
\end{equation}
for all $1\leq j\leq m$.
\end{thm}

\textit{Comments on Theorem \ref{thm1.1}}

\textit{1.Prescribed blow-up radii.}
For $m=1$, our solution exhibits the standing ring blow-up dynamics
of Raphael and Szeftel \cite{Ring}. In the single-ring case,
the scaling symmetry of the equation allows one to prescribe the
limiting radius. For $m\geq 2$, this symmetry preserves the ratios
of the radii, while our construction allows all $m$ limiting radii
to be prescribed independently, subject only to positivity and
pairwise distinctness.

\textit{2.Simultaneous blow-up.}
Fibich, Gavish and Wang \cite{FibichGavishWang2007}
suggested that two well-separated standing rings for the quintic
NLS could be made to blow up at the same time by varying the
initial amplitude of one of them. Our construction realizes this
scenario for $m$ rings in three dimensions. To synchronize the
bubbles, we fix the initial scale of the first bubble and use a
topological argument, as in Fan's multipoint construction
\cite{Fan} to select the remaining $m-1$ initial scales.

\textit{3.The exact log-log blow-up law.}
In the final subsection of this paper, we actually sharpen the
two-sided bounds on the concentration scales in \eqref{eq1.8} by determining
their leading-order coefficient. More precisely, we prove that

$$\lambda_j(t)= \bigl(\sqrt{2\pi}+o(1)\bigr)\sqrt\frac{T-t}{\log|\log(T-t)|} \quad \text{as } t\to T,\quad \forall 1\leq j\leq m.$$

In particular, $\lambda_j(t)/\lambda_k(t)\to 1$ for every $j,k$,
regardless of the prescribed radii. The contribution of each bubble
to the squared gradient norm, however, is weighted by the area
$4\pi x_{j,\infty}^2$ of its limiting sphere. Since the profiles
concentrate at distinct radii, their leading-order contributions add,
and the decomposition in Theorem~\ref{thm1.1} yields
$$\lim_{t\to T}\frac{T-t}{\log|\log(T-t)|}\|\nabla u(t)\|_{L^2(\mathbb R^3)}^2=2\|Q'\|_{L^2(\mathbb R)}^2\sum_{j=1}^m x_{j,\infty}^2.
$$
Moreover, our coefficient $\sqrt{2\pi}$ agrees with that of the
mass-critical log-log law of Merle and Raphael
\cites{Upper,Lower}. For the three-dimensional quintic NLS,
Holmer and Roudenko \cite{HolmerRoudenkoSphere} also obtained
a precise asymptotic law for concentration on a single sphere.

\textit{4.Interaction between the bubbles.}
In our construction, each bubble obeys the same exact log-log law
as a single bubble. Thus the interaction between distinct rings
is of lower order in the local blow-up dynamics near each ring.
While in strongly interacting configurations, interaction terms enter
the leading-order of the modulation equations and may determine the
concentration scales or the relative motion of the bubbles. 

For example, Martel and Raphael \cite{MartelRaphael2018} constructed a finite-time blow-up solution of the two-dimensional mass-critical NLS in which the bubble centers converge to a common point and their interaction leads to a blow-up rate faster than the pseudoconformal rate. For the six-dimensional energy-critical wave equation, Jendrej \cite{JendrejTwoBubbleWave} constructed a two-bubble solution in which interaction with the larger bubble drives the exponential concentration of the smaller one in infinite time. Interaction can also govern the relative motion of solitary waves, as in the work of Pilod and Valet \cite{pilod2024dynamics} on the Zakharov--Kuznetsov equation, where it provides the leading-order force in the equation for the separation of two waves with nearly equal speeds.

\subsection{Strategy and structure of the paper}

As mentioned above, the outside smoothness is essential for the construction of multi-bubble solutions. In this paper, we achieve it within the bootstrap framework by an approach that differs from the previous work, in that it does not rely on any prior global rough control.

The whole argument relies on two technical ingredients. First, inspired by \cite{Ring}, when estimating terms whose support is away from the origin, we can take advantage of one-dimensional Sobolev embeddings. Second, we restrict our bootstrap discussion to the time regime where all scaling parameters $\lambda_j$ are comparable, which significantly simplifies estimates in the intersecting regions between different bubbles.

The paper is organized as follows. In Section \ref{s2}, we introduce a modified profile $\widetilde Q_{b}$ that is actually used to approximate the log-log blow-up solution and collect its main properties. In Section \ref{s3}, we formulate our bootstrap framework in the regime where all scaling parameters  $\lambda_j$ are comparable and derive the modulation estimates. In Section \ref{s4}, we establish the log–log blow-up dynamics by means of a local virial estimate and a Lyapounov functional control. In Section \ref{s5}, we establish the outside smoothness property, which allows us to complete the multi-bubble construction. In Section \ref{s6}, we  complete the proof of our main theorem.


\subsection{Notation}
Throughout this paper, $\alpha$ denotes a universal small enough constant that will be fix in the very end of the paper, $\delta(\alpha)$ denotes a positive constant such that $\delta(\alpha)\to 0$ as $\alpha\to 0$. $x$ will always denote a variable in $\R^3$ and $y$ will always denote a variable in $\R$. For any $s>0$, $\nabla^s$ denotes the Fourier integral operator $\widehat{\nabla^s f}(\xi)=|\xi|^s \hat f(\xi)$ and $\Lambda$ denotes $\Lambda =\frac{N}{2}+y\cdot \nabla$ where dimension $N=1$ for most of the time.

We use $C$ to denote any positive universal constants which are not important. $A\lesssim B$ denotes $A\leq CB$ and $A\gtrsim B$ denotes $A\geq CB$. We write $A\sim B$ if both $A\lesssim B$ and $A\gtrsim B$ hold true.

\section{Overview of the nonlinear profile}\label{s2}

Following the approach of Merle and Raphaël, we approximate the solution $u$ by a modified profile $\widetilde Q_b$, rather than by the standard ground state $Q$ itself. The main properties of $\widetilde Q_b$ needed for our analysis are summarized in the following proposition. For the construction of this profile and the proofs of these properties, we refer the reader to Subsection 2.1 of \cite{Lower}.

\begin{prop}\label{prop1.2}
For every sufficiently small $\eta>0$, there exists $\epsilon^*(\eta)>0$ and $b^*(\eta)>0$ such that both $\epsilon^*(\eta)\to 0$ and $b^*(\eta)\to 0$ as $\eta \to 0$. For any $0<b<b^*(\eta)$, define 
$$R_b=\frac{2}{b}\sqrt{1-\eta}, \quad R_b^-=\sqrt{1-\eta}R_b,$$
and let $\phi_b$ be a smooth cut-off function such that $\phi_b(y)=\begin{cases}1,\,&|y|\leq R_b^-,\\0,\,&|y|\geq R_b.\end{cases}$ Then there exists a unique radial solution $Q_b\in H^1(\R)$ satisfying the following system:
\begin{equation}
\begin{cases}
\Delta Q_b-Q_b+ib\Lambda Q_b+Q_b|Q_b|^4=0,\\
P_b\triangleq Q_b e^{i\frac{b|y|^2}{4}}>0\text{ in }(-R_b,R_b),\\
Q_b(0)\in (Q(0)-\eta^*(b),Q(0)+\eta^*(b)),\quad Q_b(R_b)=0.
\end{cases}
\end{equation}
We next introduce the truncated profile $\widetilde Q_b(y)$ and the associated error term $\Psi_b$ by
\begin{equation}
\widetilde Q_b(y)=Q_b(y)\phi_b(y)
\end{equation}
and 
\begin{equation}
\Psi_b=-(\Delta \widetilde Q_b-\widetilde Q_b+ib\Lambda \widetilde Q_b+\widetilde Q_b|\widetilde Q_b|^4).
\end{equation}

Then there exists a unique even solution $\zeta_b$ to the corresponding linear equation, subject to the following energy condition.
\begin{equation}
\begin{cases}
\Delta \zeta_b-\zeta_b+ib\Lambda \zeta_b=\Psi_b,\\
\int |\nabla \zeta_b|^2<\infty.
\end{cases}
\end{equation}
Define $\Gamma_b=\lim\limits_{|y|\to \infty}|y||\zeta_b(y)|^2$. Then there holds the following estimates:
\begin{equation}\label{eq1.10}
e^{-(1+C\eta)\frac{\pi}{b}}\leq \Gamma_b \leq e^{-(1-C\eta)\frac{\pi}{b}},
\end{equation}
\begin{equation}
\|\widetilde Q_b\|_{H^s}\lesssim_s 1, \quad \forall s\geq 0,
\end{equation}
\begin{equation}\label{eq1.12}
\|\widetilde Q_b\|_2^2-\|Q\|_2^2\sim b^2,
\end{equation}
\begin{equation}
\left\|e^{(1-\eta)\frac{\theta(bx)}{b}}(\widetilde Q_b-Q)\right\|_{C^3}+\left\|e^{(1-\eta)\frac{\theta(bx)}{b}}\left(\frac{\partial}{\partial b}\widetilde Q_b+i\frac{|y|^2}{4}Q\right)\right\|_{C^2}\to 0 \text{ as } b\to 0,
\end{equation}
where
\begin{equation}
\theta(w)=1_{0\leq w\leq 2}\int_0^w \sqrt{1-\frac{z^2}{4}}\,dz+1_{w>2}\frac{\theta(2)}{2}w
\end{equation}
and $\theta(2)=\frac{\pi}{2}$.
\end{prop}

\section{Bootstrap argument and modulation argument}\label{s3}
To localize the analysis near each blow-up ring, we first introduce three cutoff functions in one dimension, denoted by $\widetilde\chi_0$, $\widetilde\chi_1$, and $\widetilde\chi$ respectively. Their definitions are as follows:
\begin{equation}
\widetilde\chi_0(y)=
\begin{cases}
1,\quad |y|\leq\frac{3}{4},\\
0,\quad |y|\geq1,
\end{cases}\quad
\widetilde\chi_1(y)=
\begin{cases}
1,\quad |y|\leq\frac{2}{3},\\
0,\quad |y|\geq\frac{3}{4},
\end{cases}\quad
\widetilde\chi(y)=
\begin{cases}
1,\quad |y|\leq 1,\\
0,\quad |y|\geq 2.
\end{cases}
\end{equation}
Using $\widetilde\chi_0$, we define the localized energy and momentum centered at $x_0$ by
\begin{equation}
E_{loc}(v,x_0)=\int_{\R} \widetilde\chi_0(y-x_0)\left(\dfrac{1}{2}|v'|^2-\dfrac{1}{6}|v|^6\right)\,dy,
\end{equation}
\begin{equation}
P_{loc}(v,x_0)=\Im \int_\R \widetilde\chi_0(y-x_0) v^\prime\bar v\,dy.
\end{equation}

For the remainder of the paper, $\eta$ denotes a sufficiently small parameter as required in Proposition \ref{prop1.2}. We choose $\alpha<\alpha^*(\eta)$ and set $a_1=C_0\eta$, where $\alpha^*(\eta)$ depends only on $\eta$ and $C_0$ is a universal constant independent of $\eta$.  We also fix two small constants $ a_2,a_3\in[\frac{1}{200},\frac{1}{100}]$. The constant $C_0$ will be specified in Subsubsection \ref{ss3.4.3} and the precise choice of $\alpha^*(\eta)$ will be determined in the very end of the paper.


\subsection{Preparation of the initial data}
In this subsection, we construct a family of suitable initial data parametrized by $2m$ parameters. The construction allows us to prescribe the initial scales and positions of the $m$ blow-up rings while ensuring the smallness and orthogonality properties required in the subsequent analysis.

\begin{prop}\label{ip}
Given $x_{1,\infty},\cdots,x_{m,\infty}\in[10,1000]$ such that $|x_{j,\infty}-x_{k,\infty}|\geq 10$, $\forall j\neq k$. Then for any $(\lambda_{1,0},\cdots,\lambda_{m,0},x_{1,0},\cdots, x_{m,0})\in (0,\delta(\alpha))^m\times (x_{1,\infty}-1,x_{1,\infty}+1)\times \cdots \times (x_{m,\infty}-1,x_{m,\infty}+1)$, there exists a corresponding radial initial data $u_0\in H^3(\R^3)$ of the form
\begin{equation}
u_0(r)=\left(\sum_{j=1}^m\dfrac{1}{\lambda_{j,0}^{\frac{1}{2}}}\widetilde Q_{b_{j,0}}\left(\dfrac{r-x_{j,0}}{\lambda_{j,0}}\right)e^{-i\gamma_{j,0}}\right)+\widetilde u_0(r),
\end{equation}
such that
\begin{equation}\label{eq2.7}
\|\epsilon_{j,0}\|_{H^1(\R)}\leq \alpha,\quad \forall 1\leq j \leq m,
\end{equation}
\begin{equation}\label{eq2.8}
0<b_{j,0}<\alpha,\quad \forall 1\leq j\leq m,
\end{equation}
\begin{equation}\label{eq2.9}
e^{\frac{\pi(1-a_2)}{b_{j,0}}}\leq -\ln \lambda_{j,0}\leq e^{\frac{\pi(1+a_2)}{b_{j,0}}},\quad \forall 1\leq j\leq m,
\end{equation}
\begin{equation}\label{eq2.10}
\int_\R |\partial_y\epsilon_{j,0}|^2+|\epsilon_{j,0}|^2e^{-|y|}\,dy\leq \Gamma_{b_{j,0}}^{1-a_3},\quad \forall 1\leq j\leq m,
\end{equation}
\begin{equation}\label{eq2.11}
\lambda_{j,0}^2|E_{loc}(u_0,x_{j,0})|+\lambda_{j,0}|P_{loc}(u_0,x_{j,0})|\leq \Gamma_{b_{j,0}}^{1000},\quad \forall 1\leq j\leq m,
\end{equation}
\begin{equation}\label{eq2.12}
\|u_0\|_{H^3\left(\{x\in \R^3:\min\limits_{1\leq j\leq m}||x|-x_{j,0}|\geq \frac{1}{250}\}\right)}\lesssim 1,
\end{equation}
\begin{equation}\label{eq2.13}
\begin{cases}
(\widetilde\epsilon_{j,0}^{1},|y|^2\Sigma_{b_{j,0}})+(\widetilde\epsilon_{j,0}^{2},|y|^2\Theta_{b_{j,0}})=0,\quad\forall 1\leq j\leq m,\\
(\widetilde\epsilon_{j,0}^{1},y\Sigma_{b_{j,0}})+(\widetilde\epsilon_{j,0}^{2},y\Theta_{b_{j,0}})=0,\quad\forall 1\leq j\leq m,\\
-(\widetilde\epsilon_{j,0}^{1},\Lambda^2\Theta_{b_{j,0}})+(\widetilde\epsilon_{j,0}^{2},\Lambda^2\Sigma_{b_{j,0}})=0,\quad\forall 1\leq j\leq m,\\
-(\widetilde\epsilon_{j,0}^{1},\Lambda\Theta_{b_{j,0}})+(\widetilde\epsilon_{j,0}^{2},\Lambda\Sigma_{b_{j,0}})=0,\quad\forall 1\leq j\leq m,
\end{cases}
\end{equation}
where $\widetilde Q_b=\Sigma_b+i\Theta_b$ and 
\begin{equation}
\widetilde\epsilon_{j,0}(y)=\widetilde\epsilon_{j,0}^{1}+i \widetilde\epsilon_{j,0}^{2}=\lambda_{j,0}^{\frac{1}{2}}\widetilde u_0(\lambda_{j,0}y+x_{j,0})e^{i\gamma_{j,0}}\widetilde\chi(\lambda_{j,0}y),\quad \forall 1\leq j\leq m,
\end{equation}

\begin{equation}
\epsilon_{j,0}(y)=\epsilon_{j,0}^{1}+i \epsilon_{j,0}^{2}=\lambda_{j,0}^{\frac{1}{2}}\widetilde u_0(\lambda_{j,0}y+x_{j,0})e^{i\gamma_{j,0}}\widetilde\chi_1(\lambda_{j,0}y),\quad \forall 1\leq j\leq m.
\end{equation}
\end{prop}

\begin{proof}
Let $w(t,y)=\frac{1}{\lambda (t)^{\frac {1}{2}}}\left (\widetilde Q_{b(t)}+\epsilon (t)\right)\left(\frac{y}{\lambda(t)}\right)e^{-i\gamma (t)}$ be a log-log blow up solution to the standard mass-critical focusing NLS on $\R$ with initial time $t_0=t_0(\alpha)$ close enough to the blow up time $T^+(w)$ such that the following estimates hold true for $t\in [t_0,T^+(w))$. The existence of such a solution, together with these estimates, is established in Lemmas 1.7 and 2.2 of \cite{Fan}.
\begin{equation}\label{w1}
\|\epsilon(t)\|_{H^1}\leq \alpha,
\end{equation}
\begin{equation}\label{w2}
0<b(t)\leq \alpha,
\end{equation}
\begin{equation}\label{w3}
e^{\frac{\pi(1-\frac{1}{200})}{b(t)}}\leq -\ln \lambda(t)\leq e^{\frac{\pi(1+\frac{1}{200})}{b(t)}},
\end{equation}
\begin{equation}\label{w4}
\int |\partial_y \epsilon|^2+|\epsilon|^2e^{-|y|}\,dy\leq \Gamma_{b(t)}^{1-\frac{1}{200}},
\end{equation}
\begin{equation}\label{w5}
\lambda^2(t)|E(w)|+\lambda|P(w)|\leq \Gamma_{b(t)}^{10000},
\end{equation}
\begin{equation}\label{w6}
\|w(t)\|_{H^3(|y|\geq \frac{1}{500})}\lesssim 1,
\end{equation}
\begin{equation}\label{w7}
\begin{cases}
(\epsilon^{1},|y|^2\Sigma_{b})+(\epsilon^{2},|y|^2\Theta_{b})=0,\\
(\epsilon^{1},y\Sigma_{b})+(\epsilon^{2},y\Theta_{b})=0,\\
-(\epsilon^{1},\Lambda^2\Theta_{b})+(\epsilon^{2},\Lambda^2\Sigma_{b})=0,\\
-(\epsilon^{1},\Lambda\Theta_{b})+(\epsilon^{2},\Lambda\Sigma_{b})=0,
\end{cases}
\end{equation}
where $\epsilon=\epsilon^1+i\epsilon^2$.

By taking $t_0$ sufficiently close to $T^+(w)$, we may additionally assume that $\lambda(t)$ is strictly decreasing on $[t_0,T^+(w))$. Consequently, for each prescribed initial scale $\lambda_{j,0}\in(0,\lambda(t_0))$, there exists a unique time $t_j\in(t_0,T^+(w))$ such that $\lambda(t_j)=\lambda_{j,0}$.

We now construct the initial data $u_0(r)$ by superposing localized profiles of $w(t_j,\cdot)$, each centered at $x_{j,0}$. More precisely, we set

$$u_0(r)=\sum\limits_{j=1}^m \widetilde\chi(r-x_{j,0})w(t_j,r-x_{j,0})=\sum\limits_{j=1}^m \widetilde\chi(r-x_{j,0})\frac{1}{\lambda_{j,0}^{\frac{1}{2}}}(\widetilde Q_{b(t_j)}+\epsilon(t_j))(\frac{r-x_{j,0}}{\lambda_{j,0}})e^{-i\gamma(t_j)},$$

Since $\supp \widetilde\chi(r-x_{j,0})\subseteq [x_{j,0}-2,x_{j,0}+2]\subseteq [5,\infty)$, each localized profile is supported away from the origin. Hence, $u_0$ defines a well-defined radial function on $\mathbb R^3$.

For each $1\leq j\leq m$, set $b_{j,0}=b(t_j)$ and $\gamma_{j,0}=\gamma(t_j)$. Since $\supp \widetilde Q_b\sim \frac{1}{b}$ and $\lambda\ll b$, the cut-off function $\widetilde\chi(r-x_{j,0})$ equals one on the support of the rescaled profile $\widetilde Q_{b_{j,0}}(\frac{r-x_{j,0}}{\lambda_{j,0}})$. It follows that 

\begin{equation}\label{R1}
\widetilde u_0(r)=\sum\limits_{j=1}^m \widetilde\chi(r-x_{j,0})\frac{1}{\lambda^{\frac{1}{2}}_{j,0}}(\epsilon(t_j))(\frac{r-x_{j,0}}{\lambda_{j,0}})e^{-i\gamma_{j,0}}.
\end{equation}

Next, we identify the localized error near each blow-up ring. Since $\supp \widetilde\chi(\lambda_{j,0}y+x_{j,0}-x_{k,0})\subseteq \{y:|\lambda_{j,0}y|\geq 3\}$ for any $k\neq j$, $\supp \widetilde\chi(\lambda_{j,0}y)\subseteq \{y:|\lambda_{j,0}y|\leq 2\}$ and $\supp\widetilde\chi_1(\lambda_{j,0}y)\subseteq \{y:|\lambda_{j,0}y|\leq 1\}$, the rescaled error functions satisfy
\begin{equation}\label{R2}
\widetilde \epsilon_{j,0}=(\epsilon(t_j))(y)\widetilde\chi(\lambda_{j,0}y),\quad \epsilon_{j,0}(y)=(\epsilon(t_j))\widetilde\chi_1(\lambda_{j,0}y).
\end{equation}

Now \eqref{w1}-\eqref{w4} and \eqref{w7} imply \eqref{eq2.7}-\eqref{eq2.10} and \eqref{eq2.13} respectively and it remains to establish the localized energy and momentum bound \eqref{eq2.11}. We first compare the localized energy of $u_0$ with the energy of the corresponding $w(t_j)$. By the definition of $E_{\mathrm{loc}}$ and the construction of $u_0$, we obtain
\begin{align*}
|E_{loc}(u_0,x_{j,0})|&=\left|\int_{|y-x_{j,0}|\leq 1}\widetilde\chi_0(y-x_{j,0})(\frac{1}{2}|\partial_y u_0|^2-\frac{1}{6}|u_0|^2)\,dy\right| \\
&=\left| \int_{|y-x_{j,0}|\leq 1}\widetilde\chi_0(y-x_{j,0})\left(\frac{1}{2}|\partial_y w(t_j,y-x_{j,0})|^2-\frac{1}{6}|w(t_j,y-x_{j,0})|^2\right)\,dy\right|\\
&\lesssim |E(w)|,
\end{align*}
where in the last step we use \eqref{w6}. An analogous calculation gives the corresponding bound for the localized momentum. Combining these two estimates with \eqref{w5}, we conclude that \eqref{eq2.11} holds.

Finally, we prove \eqref{eq2.12}. Since $u_0(x)$ is supported in a bounded region away from the origin, we have
\begin{align*}
\|u_0(x)\|_{H^3\left(\{x\in \R^3:\min\limits_{1\leq j\leq m}||x|-x_{j,0}|\geq \frac{1}{250}\}\right)}&\lesssim \|u_0(r)\|_{H^3\left(\{r\in \R^+:\min\limits_{1\leq j\leq m}|r-x_{j,0}|\geq \frac{1}{250}\}\right)}\\
&\leq \sum_{j=1}^m \|w(t_j,y)\|_{H^3(\{y\in\R:|y|\geq \frac{1}{500}\})}
\end{align*}
The desired bound then follows from the uniform $H^3$ estimate \eqref{w6}.
\end{proof}

\subsection{Setting of the bootstrap}
From now on, $u$ will always denote a solution to \eqref{eq1.1} with initial data constructed in Proposition \ref{ip} and maximal lifespan $[0,T^+)$.

We first recall a modulation result from Lemma 2 of \cite{Upper}. There exists a constant $\alpha_0>0$ such that, whenever $v\in H^1(\mathbb R)$ satisfies the following three conditions:
\begin{equation}\label{star}
E(v)\leq \alpha_0 \int_\R |v'|^2,\quad 0\leq \int_\R |v|^2-|Q|^2\leq \alpha_0,\quad \|v-Q\|_{H^1}\leq \alpha_0,
\end{equation}
one can find parameters $(\widetilde\lambda,\widetilde\gamma,\widetilde x,\widetilde b)$, depending continuously on $v$, such that the associated error 
$$\widetilde\epsilon(y)\triangleq e^{i\widetilde \gamma}\widetilde\lambda^{\frac{1}{2}}v(\widetilde \lambda y+\widetilde x)-\widetilde Q_{\widetilde b}$$
satisfies the prescribed orthogonality conditions. For each $1\le j\le m$, we localize $u$ near the j-th prescribed blow-up ring by setting
$$\widetilde u_j(t,y)=\widetilde \chi(y-x_{j,0})u(t,y).$$


It follows from the continuity of the solution and the initial-data construction that there exists a universal constant $\alpha_1>0$ such that,
as long as $\|u(t)-u(0)\|_{H^1(\R^3)}\leq \alpha_1$, every $\widetilde u_j$ satisfy \eqref{star}. We therefore define $\widetilde T^+$ as the maximal time up to which this closeness condition remains valid:
$$\widetilde T^{+}=\sup \{t\in[0,T^+):\forall \tau\in[0,t),\|u(t)-u(0)\|_{H^1(\R^3)}\leq \alpha_1\}.$$

Applying the modulation result to each localized function, we obtain continuous parameter functions  $\{\lambda_j(t),\gamma_j(t),x_j(t),b_j(t)\}$ defined on $[0,\widetilde T^+)$ such that
$$\widetilde \epsilon _j(t,y)\triangleq e^{i\gamma(t)}\lambda_j(t)\widetilde u_j(t,\lambda_j(t)y+x_j(t))-\widetilde Q_{b_j(t)}$$
satisfies the corresponding orthogonality conditions. In addition, since the decomposition in Proposition \ref{ip} agrees with the above modulation decomposition at $t=0$ and $\widetilde\epsilon_{j,0}$ already satisfies the required orthogonality conditions, we may choose the modulation parameters so that $\lambda_{j}(0)=\lambda_{j,0}$, $\gamma_{j}(0)=\gamma_{j,0}$, $x_{j}(0)=x_{j,0}$ and $b_{j}(0)=b_{j,0}$.
We next introduce the further truncated error and the associated localized solution by
$$\epsilon_j(t,y)=\widetilde\epsilon_j(t,y)\widetilde\chi_1(\lambda_j(t)y)=\epsilon_j^1+i\epsilon_j^2,$$
and 
$$u_j(t,y)=\widetilde \chi_1(y-x_j(t))u(t,y).$$ 
Clearly as long as $\lambda_j\ll b_j$, $\epsilon_j$ also satisfy the orthogonality conditions. Moreover, provided that $|x_j(t)-x_{j,0}|\ll1$, the localized solution $u_j$ admits the following decomposition:
\begin{equation*}
\begin{aligned}
u_j(t,y)=&\widetilde \chi_1(y-x_j(t))u(t,y)\\
=&\widetilde\chi(y-x_{j,0})\widetilde \chi_1(y-x_j(t))u(t,y)\\
=&\widetilde \chi_1(y-x_j(t))\frac{1}{\lambda_j(t)^{\frac{1}{2}}}\left(\widetilde Q_{b_j(t)}+\widetilde\epsilon_j(t)\right)\left(\dfrac{y-x_j(t)}{\lambda_j(t)}\right)e^{-i\gamma_j(t)}\\
=&\frac{1}{\lambda_j(t)^{\frac{1}{2}}}\left(\widetilde Q_{b_j(t)}+\epsilon_j(t)\right)\left(\dfrac{y-x_j(t)}{\lambda_j(t)}\right)e^{-i\gamma_j(t)}.
\end{aligned}
\end{equation*}

We have thus obtained a modulation decomposition that remains valid on $[0,\widetilde T^+)$. To analyze the evolution of the solution, we first restrict attention to the time interval on which the scales $\lambda_j$ remain mutually comparable. The following lemma formulates the bootstrap assumptions on this interval and states the improved estimates that will be proved later.

\begin{lem}\label{lem2.1}
Let $\delta>0$ be a small enough universal constant. For solutions $u$ to \eqref{eq1.1} described above, define
\begin{equation}
 T^{++}=\sup \{t\in[0,\widetilde T^+):\frac{1}{100}\leq \frac{\lambda_j}{\lambda_1}(\tau)\leq 100,\;\forall \tau \in [0,t),\;\forall 2\leq j\leq m \},
\end{equation}
and $s_{j,0}=e^{\frac{(1-a_1)\pi}{b_{j,0}}}$, $s_j=s_{j,0}+\int \frac{1}{\lambda_j^2}\,dt$, $\forall 1\leq j\leq m$.
We assume the following bootstrap hypotheses hold in $[0,T]\subseteq\ [0,T^{++})$:

\begin{equation}
\sum_{j=1}^m |b_j|+\|\epsilon_j\|_{H^1(\R)}\leq 10 \alpha^{\frac{1}{2}},
\end{equation}
\begin{equation}\label{eq2.19}
e^{\frac{\pi(1-7a_2)}{b_j}}\leq -\ln \lambda_j \leq e^{\frac{\pi(1+7a_2)}{b_j}},\quad \forall 1\leq j\leq m,
\end{equation}
\begin{equation}\label{eq2.20}
\frac{\pi}{10 \ln s_j}\leq b_j \leq \frac{10 \pi}{\ln s_j},\quad \forall 1\leq j\leq m,
\end{equation}
\begin{equation}\label{eq2.21}
\int_\R |\partial_y \epsilon_j|^2+|\epsilon_j|^2 e^{-|y|}\,dy\leq \Gamma_{b_j}^{1-4a_3},\quad\forall 1\leq j \leq m,
\end{equation}
\begin{equation}\label{eq2.22}
\lambda_j(t_2)\leq 3\lambda_j(t_1),\quad \forall 0\leq t_1\leq t_2\leq T,\quad \forall 1\leq j\leq m,
\end{equation}
\begin{equation}\label{eq2.23}
\sum_{j=1}^m |x_j(t)-x_{j,0}|\leq \frac{1}{1000},
\end{equation}
\begin{equation}\label{eq2.24}
\|u\|_{H^{\frac{3}{2}}\left(\{x\in \R^3:\min\limits_{1\leq j\leq m} ||x|-x_{j,0}|\geq \frac{1}{2}\}\right)}\lesssim \left(\frac{1}{\lambda_1}\right)^{4\delta},
\end{equation}
\begin{equation}\label{eq2.25}
\|u\|_{H^3(\R^3)}\lesssim \left(\frac{1}{\lambda_1}\right)^{3+\delta},
\end{equation}
\begin{equation}\label{eq2.26}
|E_{loc}(u(t),x_j(t))-E_{loc}(u_0,x_{j,0})|\leq \left(\frac{1}{\lambda_j}\right)^{\frac{3}{2}},\quad \forall 1\leq j \leq m,
\end{equation}
\begin{equation}
|P_{loc}(u(t),x_j(t))-P_{loc}(u_0,x_{j,0})|\leq \left(\frac{1}{\lambda_j}\right)^{\frac{1}{2}},\quad \forall 1\leq j \leq m.
\end{equation}

Then there hold the following improved bootstrap estimates in $[0,T]$:

\begin{equation}\label{eq2.28}
\sum_{j=1}^m |b_j|+\|\epsilon_j\|_{H^1(\R)}\leq 5 \alpha^{\frac{1}{2}},
\end{equation}
\begin{equation}\label{eq2.29}
e^{\frac{\pi(1-6a_2)}{ b_j}}\leq -\ln \lambda_j \leq e^{\frac{\pi(1+6a_2)}{b_j}},\quad \forall 1\leq j\leq m,
\end{equation}
\begin{equation}\label{eq2.30}
\frac{(1-4a_1)\pi}{ \ln s_j}\leq b_j \leq \frac{(1+4a_1) \pi}{\ln s_j},\quad \forall 1\leq j\leq m,
\end{equation}
\begin{equation}\label{eq2.31}
\int_\R |\partial_y \epsilon_j|^2+|\epsilon_j|^2 e^{-|y|}\,dy\leq \Gamma_{b_j}^{1-3a_3},\quad\forall 1\leq j \leq m,
\end{equation}
\begin{equation}\label{eq2.32}
\lambda_j(t_2)\leq 2\lambda_j(t_1),\quad \forall 0\leq t_1\leq t_2\leq T,\quad \forall 1\leq j\leq m,
\end{equation}
\begin{equation}\label{eq2.33}
\sum_{j=1}^m |x_j(t)-x_{j,0}|\leq \frac{1}{2000},
\end{equation}
\begin{equation}\label{eq2.34}
\|u\|_{H^{\frac{3}{2}}\left(\{x\in \R^3:\min\limits_{1\leq j\leq m} ||x|-x_{j,0}|\geq \frac{1}{2}\}\right)}\lesssim \left(\frac{1}{\lambda_1}\right)^{\frac{39}{40}\delta},
\end{equation}
\begin{equation}\label{eq2.35}
\|u\|_{H^3(\R^3)}\lesssim \left(\frac{1}{\lambda_1}\right)^{3+\frac{9}{10}\delta},
\end{equation}
\begin{equation}\label{eq2.36}
|E_{loc}(u(t),x_j(t))-E_{loc}(u_0,x_{j,0})|\leq \left(\frac{1}{\lambda_j}\right)^{1+2\delta},\quad \forall 1\leq j \leq m,
\end{equation}
\begin{equation}\label{eq2.37}
|P_{loc}(u(t),x_j(t))-P_{loc}(u_0,x_{j,0})|\leq \left(\frac{1}{\lambda_j}\right)^{0.1},\quad \forall 1\leq j \leq m.
\end{equation}
\end{lem}

\subsection{Modulation estimates}
Direct computation shows that $u_j$ satisfy
\begin{equation*}
i\partial_t u_j=-\partial^2_y u_j-|u_j|^4u_j+F_j,
\end{equation*}
where
\begin{equation*}
\begin{split}
\qquad F_j(t,y)&=-i\partial_y\widetilde\chi_1(y-x_j)\frac{dx_j}{dt}u(t,y)+2\partial_y\widetilde\chi_1(y-x_j)\partial_y u(t,y)+\partial^2_y \widetilde\chi_1(y-x_j)u(t,y)\\
&+(\widetilde\chi_1^5-\widetilde\chi_1)(y-x_j)|u|^4u(t,y)-\widetilde\chi_1(y-x_j)(|u|^2u+\frac{2}{y}\partial_y u)(t,y).
\end{split}
\end{equation*}

Following the approach of \cite{Fan}, we first verify that $F_j$ has sufficient regularity to derive the standard modulation estimates for $u_j$. Note the support of $\widetilde\chi_1(y-x_j)$ stays away from the origin, while the supports of its first and second derivatives and of $(\widetilde\chi_1^5-\widetilde\chi_1)(y-x_j)$ stay away from the blow-up points. Consequently, the one-dimensional Sobolev embedding $H^{1/2}(\mathbb R)\hookrightarrow L^\infty(\mathbb R)$ (see \cite{1-dimSobolev}) can be used to estimate all terms in $F_j$. In addition, applying the bootstrap hypothesis \eqref{eq2.24} to the first four terms, we obtain
\begin{equation}\label{eq*3.4}
|F_j|_{L^\infty}\lesssim (\frac{1}{\lambda_1})^{5\delta} \left\|\frac{dx_j}{dt}\right\|_{L^\infty}+(\frac{1}{\lambda_1})^{25\delta}+(\frac{1}{\lambda_1})^{\frac{3}{2}+\frac{1}{2}\delta}\leq (\frac{1}{\lambda_1})^{5\delta} \left\|\frac{dx_j}{dt}\right\|_{L^\infty}+(\frac{1}{\lambda_1})^2.
\end{equation}


The forcing term $F_j$ introduced above gives rise to an additional term in the evolution equation for $\epsilon_j$ that is absent in the standard NLS setting. We denote this term by
\begin{equation}
G_j(s,y)\triangleq e^{i\gamma_j(s)}\lambda_j^{\frac{5}{2}}(s)F_j(s,\lambda_j y+x_j(s)).
\end{equation}
Since $\lambda_j^{\frac{3}{2}}(\frac{1}{\lambda_1})^{5\delta}\to 0$ as $\alpha\to 0$, the additional contribution involving $dx_j/ds_j$ in $F_j$ can also be controlled as small perturbations. Adapting an argument similar to Appendix A of \cite{Upper}, we obtain

\begin{equation}
\left|\frac{dx_j}{ds_j}\frac{1}{\lambda_j}\right|\leq C \left(\int |\partial_y \epsilon_j|^2+|\epsilon_j|^2e^{-|y|}\right)^{\frac{1}{2}}+e^{-\frac{C}{b_j}}\lesssim 1.
\end{equation}
Combining this bound with \eqref{eq*3.4}, we conclude that  $|G_j|_{L^\infty}\lesssim\lambda_j^{\frac{1}{2}}$. Since $\lambda_j \ll \Gamma_{b_j}$, the additional forcing term is sufficiently small for the modulation argument to proceed along the lines of Appendix A of \cite{Stability} and Lemma 3 of \cite{Upper}. We record the resulting estimates in the following lemma.


\begin{lem}\label{lem3.1}
Under the bootstrap hypotheses in Lemma \ref{lem2.1}, the following estimates hold for all $t\in[0,T]$.
\begin{equation}
\left|\frac{db_j}{ds_j}\right|+\left|\frac{1}{\lambda_j}\frac{d\lambda_j}{ds_j}+b_j\right|\leq C\left(\int |\partial_y \epsilon_j|^2+|\epsilon_j|^2 e^{-|y|}\right)+\Gamma_{b_j}^{1-C\eta}+C|E(\widetilde Q_{b_j}+\epsilon_j)|,
\end{equation}
\begin{equation}
\begin{aligned}
&\left|\frac{dx_j}{ds_j}\frac{1}{\lambda_j}\right|+\left| \frac{d\widetilde \gamma_j}{ds_j}-\frac{1}{\|\Lambda Q\|_{L^2}^2}(L_+\epsilon_j^1,\Lambda^2 Q)\right|\\
\leq& \delta(\alpha)\left(\int |\partial_y\epsilon_j|^2+|\epsilon_j|^2 e^{-|y|}\right)^{\frac{1}{2}}+\Gamma_{b_j}^{1-C\eta}+C|P(\widetilde Q_{b_j}+\epsilon_j)|,
\end{aligned}
\end{equation}
where $\widetilde \gamma_j=-s_j-\gamma_j$ and $L_+=-\Delta+1-5Q^4$.
\end{lem}

\begin{proof}
As mentioned before, our $\epsilon_j$ satisfy:
\begin{equation}\label{eq*3.9}
\begin{aligned}
\partial_{s_j}\epsilon_j^1=&M_-(\epsilon_j)-b_j\Lambda\epsilon_j^1-R_2(\epsilon_j)+\Im(\Psi_{b_j})+\Im(G_j)-\frac{db_j}{ds_j}(\partial_b\Gamma_{b_j})+\left(\frac{1}{\lambda_j}\frac{d\lambda_j}{ds_j}+b_j\right)\Lambda\Sigma_{b_j}\\
&+\frac{d\widetilde \gamma_j}{ds_j}\Theta_{b_j}+\frac{1}{\lambda_j}\frac{dx_j}{ds_j}\partial_y\Sigma_{b_j}+\left(\frac{1}{\lambda_j}\frac{d\lambda_j}{ds_j}+b_j\right)\Lambda\epsilon_j^1+\frac{d\widetilde \gamma_j}{ds_j}\epsilon_j^2+\frac{1}{\lambda_j}\frac{dx_j}{ds_j}\partial_y\epsilon_j^1
\end{aligned}
\end{equation}

\begin{equation}\label{eq*3.10}
\begin{aligned}
\partial_{s_j}\epsilon_j^2=&-M_+(\epsilon_j)-b_j\Lambda\epsilon_j^2+R_1(\epsilon_j)-\Re(\Psi_{b_j})-\Re(G_j)-\frac{db_j}{ds_j}(\partial_b\Theta_{b_j})+\left(\frac{1}{\lambda_j}\frac{d\lambda_j}{ds_j}+b_j\right)\Lambda\Theta_{b_j}\\
&-\frac{d\widetilde \gamma_j}{ds_j}\Sigma_{b_j}+\frac{1}{\lambda_j}\frac{dx_j}{ds_j}\partial_y\Theta_{b_j}+\left(\frac{1}{\lambda_j}\frac{d\lambda_j}{ds_j}+b_j\right)\Lambda\epsilon_j^2-\frac{d\widetilde \gamma_j}{ds_j}\epsilon_j^1+\frac{1}{\lambda_j}\frac{dx_j}{ds_j}\partial_y\epsilon_j^2
\end{aligned}
\end{equation}
where $M(\epsilon_j)=M_+(\epsilon_j)+iM_-(\epsilon_j)=-\partial_y^2\epsilon_j+\epsilon_j+R(\epsilon_j)+\widetilde Q_{b_j}|\widetilde Q_{b_j}|^4$ and $R(\epsilon_j)=R_1(\epsilon_j)+iR_2(\epsilon_j)$ collects all terms of order at least two in $\epsilon_j$ in the expansion of $(\epsilon_j+\widetilde Q_{b_j})|\epsilon_j+\widetilde Q_{b_j}|^4$.

Plugging $(\epsilon_j^1,\Lambda\Theta_{b_j})-(\epsilon_j^2,\Lambda\Sigma_{b_j})=0$ into $E(\widetilde Q_{b_j}+\epsilon_j)$, we obtain
\begin{equation}
\begin{aligned}
2E(\widetilde Q_{b_j}+\epsilon_j)=&2E(Q_{b_j})+\int|\partial_y\epsilon_j|^2-2(\epsilon_j^1,\Sigma_{b_j}-\Re(\Psi_{b_j}))\\
-&2(\epsilon_j^2,\Theta_{b_j}-\Im(\Psi_{b_j}))-\int F(\epsilon_j)\\
=&2E(Q_{b_j})+\int|\partial\epsilon_j|^2-2(\epsilon_j^1,\Sigma_{b_j}-\Re(\Psi_{b_j}))-2(\epsilon_j^2,\Theta_{b_j}-\Im(\Psi_{b_j}))\\
-&((\epsilon_j^1)^2,|\widetilde Q_{b_j}|^2(5\Sigma_{b_j}^2+\Theta_{b_j}^2))-((\epsilon_j^2)^2,|\widetilde Q_{b_j}|^2(5\Theta_{b_j}^2+\Sigma_{b_j}^2))\\
-&(\epsilon_j^1\epsilon_j^2,8\Sigma_{b_j}\Theta_{b_j}|\widetilde Q_{b_j}|^2)-\frac{1}{3}\int \widetilde F(\epsilon_j),
\end{aligned}
\end{equation}
where  $F(\epsilon_j)$ collects all terms of order at least two in $\epsilon_j$ in the expansion of $|\epsilon_j+\widetilde Q_{b_j}|^6$ and $\widetilde F(\epsilon_j)$ collects all terms of order at least three in $\epsilon_j$ in the expansion of $|\epsilon_j+\widetilde Q_{b_j}|^6$.

Moreover, since  $\widetilde Q_{b_j}e^{i\frac{b_j|y|^2}{4}}$ is real, the momentum admits the following representation:
\begin{equation}\label{eq*3.12}
P(\widetilde Q_{b_j}+\epsilon_j)=\Im(\int \partial_y\epsilon_j\bar\epsilon_j)+2(\partial_y\Theta_{b_j},\epsilon_j^1)-2(\partial_y\Sigma_{b_j},\epsilon_j^2).
\end{equation}

Take the inner product of \eqref{eq*3.9} with $-\Lambda \Theta_{b_j}$ and of \eqref{eq*3.10} with $\Lambda\Sigma_{b_j}$ and sum the obtained identities, we get:
\begin{equation}\label{eq*3.13}
\begin{aligned}
&2 E(\widetilde Q_{b_j}+\epsilon_j)-\int |\partial_y\epsilon_j|^2+\frac{1}{3}\int F(\epsilon_j)-(R_2(\epsilon_j),\Lambda\Theta_{b_j})-(R_1(\epsilon_j),\Lambda\Sigma_{b_j})\\
+&(\epsilon_j^1,\Re \Lambda\Psi_{b_j})+(\epsilon_j^2,\Im \Lambda\Psi_{b_j})+(\Im G_j,\Lambda\Theta_{b_j})+(\Re G_j,\Lambda\Sigma_{b_j})\\
=&\frac{db_j}{ds_j}\left[ (\partial_{b}\Sigma_{b_j},\Lambda\Theta_{b_j})-(\partial_{b}\Theta_{b_j},\Lambda\Sigma_{b_j})+(\epsilon_j^2,\Lambda(\partial_b\Sigma_{b_j}))-(\epsilon_j^1,\Lambda(\partial_b\Theta_{b_j}))\right]\\
+&\frac{1}{\lambda_j}\frac{dx_j}{ds_j}\left[(\epsilon_j^1,\partial_y\Lambda\Theta_{b_j})-(\epsilon_j^2,\partial_y\Lambda\Sigma_{b_j})\right]+\frac{d\widetilde\gamma_j}{ds_j}\left[-(\epsilon_j^2,\Lambda\Theta_{b_j})-(\epsilon_j^1,\Lambda\Sigma_{b_j})\right].
\end{aligned}
\end{equation}

Take the inner product of \eqref{eq*3.9} with $|y|^2\Sigma_{b_j}$ and of \eqref{eq*3.10} with $|y|^2\Theta_{b_j}$ and sum the obtained identities, we get:
\begin{equation}\label{eq*3.14}
\begin{aligned}
&(\epsilon_j^1,|y|^2\Im \Psi_{b_j})-(\epsilon_j^2,|y|^2\Re\Psi_{b_j})+(R_2(\epsilon_j),|y|^2\Sigma_{b_j})\\
-&(R_1(\epsilon_j),|y|^2\Theta_{b_j})-(\Im G_j,|y|^2\Sigma_{b_j})+(\Re G_j,|y|^2\Theta_{b_j})\\
=&\frac{db_j}{ds_j}\left[(\epsilon_j^1,|y|^2\partial_b\Sigma_{b_j})+(\epsilon_j^2,|y|^2\partial_b\Theta_{b_j})-(\partial_b\Sigma_{b_j},|y|^2\Sigma_{b_j})-(\partial_b\Theta_{b_j},|y|^2\Theta_{b_j})\right]\\
+&\left(\frac{1}{\lambda_j}\frac{d\lambda_j}{ds_j}+b_j\right)\left[-|y\widetilde Q_{b_j}|_2^2-(\epsilon_j^1,\Lambda(|y|^2\Sigma_{b_j}))-(\epsilon_j^2,\Lambda(|y|^2\Theta_{b_j}))\right]\\
+&\frac{d\widetilde\gamma_j}{ds_j}\left[(\epsilon_j^2,|y|^2\Sigma_{b_j})-(\epsilon_j^1,|y|^2\Theta_{b_j})\right]+\frac{1}{\lambda_j}\frac{dx_j}{ds_j}\left[-(\epsilon_j^1,\partial_y(|y|^2\Sigma_{b_j}))-(\epsilon_j^2,\partial_y(|y|^2\Theta_{b_j}))\right].
\end{aligned}
\end{equation}

Take the inner product of \eqref{eq*3.9} with $\Lambda^2 \Theta_{b_j}$ and of \eqref{eq*3.10} with $-\Lambda^2\Sigma_{b_j}$ and sum the obtained identities, we get:
\begin{equation}\label{eq*3.15}
\begin{aligned}
-&(M_-(\epsilon_j),\Lambda^2\Theta_{b_j})-(M_+(\epsilon_j),\Lambda^2\Sigma_{b_j})+b_j\left[-(\epsilon_j^1,\Lambda^3\Theta_{b_j})+(\epsilon_j^2,\Lambda^3\Sigma_{b_j})\right]+(R_2(\epsilon_j),\Lambda^2\Theta_{b_j})\\
+&(R_1(\epsilon_j),\Lambda^2\Sigma_{b_j})-(\Im \Psi_{b_j},\Lambda^2\Theta_{b_j})-(\Re \Psi_{b_j},\Lambda^2\Sigma_{b_j})-(\Im G_j,\Lambda^2\Theta_{b_j})-(\Re G_j,\Lambda^2\Sigma_{b_j})\\
=&\frac{db_j}{ds_j}\left[(\epsilon_j^1,\Lambda^2\partial_b\Theta_{b_j})-(\epsilon_j^2,\Lambda^2\partial_b\Sigma_{b_j})-(\partial_b\Sigma_{b_j},\Lambda^2\Theta_{b_j})+(\partial_b\Theta_{b_j},\Lambda^2\Sigma_{b_j})\right]\\ 
+&\left(\frac{1}{\lambda_j}\frac{d\lambda_j}{ds_j}+b_j\right)\left[2(\Lambda\Sigma_{b_j},\Lambda^2\Theta_{b_j})-(\epsilon_j^1,\Lambda^3\Theta_{b_j})+(\epsilon_j^2,\Lambda^3\Sigma_{b_j})\right]\\
+&\frac{d\widetilde \gamma_j}{ds_j}\left[-|\Lambda\widetilde Q_{b_j}|_2^2+(\epsilon_j^2,\Lambda^2\Theta_{b_j})+(\epsilon_j^1,\Lambda^2\Sigma_{b_j})\right]+\frac{1}{\lambda_j}\frac{dx_j}{ds_j}\left[-(\epsilon_j^1,\partial_y\Lambda^2\Theta_{b_j})+(\epsilon_j^2,\partial_y \Lambda^2\Sigma_{b_j})\right].
\end{aligned}
\end{equation}

Take the inner product of \eqref{eq*3.9} with $y\Sigma_{b_j}$ and of \ref{eq*3.10} with $y\Theta_{b_j}$ and sum the obtained identities, we get:
\begin{equation}\label{eq*3.16}
\begin{aligned}
-&2(\epsilon_j^2,\partial_y\Sigma_{b_j})-2(\epsilon_j^1,\partial_y\Theta_{b_j})+(\epsilon_j^1,y\Im \Psi_{b_j})-(\epsilon_2,y\Re\Psi_{b_j})+(R_2(\epsilon_j),y\Sigma_{b_j})-(R_1(\epsilon_j),y\Theta_{b_j})\\
-&(\Im \Psi_{b_j},y\Sigma_{b_j})+(\Re\Psi_{b_j},y\Theta_{b_j})-(\Im G_j,y\Sigma_{b_j})+(\Re G_j,y\Theta_{b_j})\\
=&\frac{db_j}{ds_j}\left[(\epsilon_j^1,y\partial_b\Sigma_{b_j})+(\epsilon_j^2,y\partial_b\Theta_{b_j})\right]+\left(\frac{1}{\lambda_j}\frac{d\lambda_j}{ds_j}+b_j\right)\left[-(\epsilon_j^1,\Lambda y\Sigma_{b_j})-(\epsilon_j^2,\Lambda y\Theta_{b_j})\right]\\
+&\frac{d\widetilde \gamma_j}{ds_j}\left[(\epsilon_j^2,y\Sigma_{b_j})-(\epsilon_j^1,y\Theta_{b_j})\right]+\frac{1}{\lambda_j}\frac{dx_j}{ds_j}\left[-\frac{1}{2}|\widetilde Q_b|_2^2-(\epsilon_j^1,\partial_y(y\Sigma_{b_j}))-(\epsilon_j^2,\partial_y(y\Theta_{b_j}))\right].
\end{aligned}
\end{equation}

We now move the terms involving $\frac{1}{\lambda_j}\frac{dx_j}{ds_j}$ that arise from $G_j$ to the right-hand sides of the four identities above. Following Appendix A of \cite{Upper}, we regard the resulting relations as a linear system for the modulation parameters. Note that the coefficients of these additional terms are bounded by $\lambda_j^{\frac{3}{2}}(\frac{1}{\lambda_1})^{5\delta}$. Thus, the additional contributions can be absorbed into the perturbative terms of the linear system, and we obtain
\begin{equation}\label{eq*3.17}
|\frac{db_j}{ds_j}|+|\frac{1}{\lambda_j}\frac{d\lambda_j}{ds_j}+b_j|+|\frac{d\widetilde \gamma_j}{ds_j}|+|\frac{1}{\lambda_j}\frac{dx_j}{ds_j}|\lesssim \left(\int |\partial_y\epsilon_j|^2+|\epsilon_j|^2e^{-|y|}\right)^{\frac{1}{2}}+\Gamma_{b_j}^{1-C\eta}.
\end{equation}

Plugging \eqref{eq*3.17} into \eqref{eq*3.4}, we get
\begin{equation}\label{eq*3.18}
\|G_j\|_{L^\infty}\lesssim\lambda_j^{\frac{1}{2}}.
\end{equation}

Plugging \eqref{eq*3.17} and \eqref{eq*3.18} into \eqref{eq*3.13}, we get
\begin{equation}\label{eq*3.19}
|\frac{db_j}{ds_j}|\leq C\left(\int |\partial_y \epsilon_j|^2+|\epsilon_j|^2 e^{-|y|}\right)+\Gamma_{b_j}^{1-C\eta}+C|E(\widetilde Q_{b_j}+\epsilon_j)|.
\end{equation}

Plugging \eqref{eq*3.17}, \eqref{eq*3.18} and \eqref{eq*3.19} into \eqref{eq*3.14}, we get
\begin{equation}\label{eq*3.20}
|\frac{1}{\lambda_j}\frac{d\lambda_j}{ds_j}|\leq C\left(\int |\partial_y \epsilon_j|^2+|\epsilon_j|^2 e^{-|y|}\right)+\Gamma_{b_j}^{1-C\eta}+C|E(\widetilde Q_{b_j}+\epsilon_j)|.
\end{equation}

Plugging \eqref{eq*3.17}, \eqref{eq*3.18} and \eqref{eq*3.12} into \eqref{eq*3.16}, we get
\begin{equation}\label{eq*3.21}
|\frac{1}{\lambda_j}\frac{dx_j}{ds_j}|\leq C\delta(\alpha)\left(\int |\partial_y\epsilon_j|^2+|\epsilon_j|^2 e^{-|y|}\right)^{\frac{1}{2}}+\Gamma_{b_j}^{1-C\eta}+C|P(\widetilde Q_{b_j}+\epsilon_j)|.
\end{equation}

Adding $(L_+(\epsilon_j^1),\Lambda^2\Sigma_{b_j})$ to both sides of \eqref{eq*3.15} and plugging \eqref{eq*3.17}, \eqref{eq*3.18} into it, we get
\begin{equation}
\left| \frac{d\widetilde \gamma_j}{ds_j}-\frac{1}{\|\Lambda Q\|_{L^2}^2}(L_+\epsilon_j^1,\Lambda^2 Q)\right|\leq C\delta(\alpha)\left(\int |\partial_y\epsilon_j|^2+|\epsilon_j|^2 e^{-|y|}\right)^{\frac{1}{2}}+\Gamma_{b_j}^{1-C\eta}.
\end{equation}
\end{proof}

To sharpen the modulation estimates obtained above, it remains to control the energy and momentum terms appearing on their right-hand sides. Under the bootstrap hypotheses, both quantities are in fact much smaller than the leading error scale $\Gamma_{b_j}^{1-C\eta}$. The following lemma makes this smallness quantitative.


\begin{lem}\label{lem3.2}
Under bootstrap hypotheses described in Lemma \ref{lem2.1}, the following estimate holds for all $t\in[0,T]$:
\begin{equation}\label{eq3.9}
|E(\widetilde Q_{b_j}+\epsilon_j)|+|P(\widetilde Q_{b_j}+\epsilon_j)|\lesssim \Gamma_{b_j}^{10}.
\end{equation}
\end{lem}
\begin{proof}
Recall that the energy of $\widetilde Q_{b_j}+\epsilon_j$ can be expressed in terms of the localized solution $\widetilde\chi_1u$ as $E(\widetilde Q_{b_j}+\epsilon_j)=\lambda_j^2 \int_\R \frac{1}{2}|\partial_y(\widetilde \chi_1u)|^2-\frac{1}{6}|\widetilde \chi_1 u|^6$. Then the bootstrap hypothesis \eqref{eq2.24}, together with the support properties of the cut-off functions, yields
\begin{equation}\label{eq3.10}
\left|\frac{1}{\lambda_j^2}E(\widetilde Q_{b_j}+\epsilon_j)-E_{loc}(u,x_j)\right|\lesssim \int_{\frac{2}{3}\leq |y-x_j|\leq 1}|\partial_y u|^2+|u|^6\,dy\leq (\frac{1}{\lambda_1})^{30\delta}.
\end{equation}

We next estimate the initial localized energy. Combining \eqref{eq2.11}, \eqref{eq2.19}, \eqref{eq2.22}, and \eqref{eq1.10}, we obtain
\begin{equation}\label{eq3.11}
|E_{loc}(u_0,x_{j,0})|\leq \left(\frac{\Gamma_{b_{j,0}}^{500}}{\lambda_{j,0}}\right)^2\leq \left(\frac{1}{\lambda_{j,0}|\ln \lambda_{j,0}|^{100}}\right)^2\lesssim \left(\frac{1}{\lambda_j|\ln\lambda_j|^{20}}\right)^2\leq \frac{\Gamma_{b_j}^{10}}{\lambda_j^2}.
\end{equation}
Combine \eqref{eq3.10}, \eqref{eq3.11} and \eqref{eq2.26} together, we obtain $|E(\widetilde Q_{b_j}+\epsilon_j)|\lesssim \Gamma_{b_j}^{10}$. The same argument, applied to the localized momentum, gives the corresponding bound for $P(\widetilde Q_{b_j}+\epsilon_j)$, which completes the proof.

\end{proof}

Substituting the energy and momentum bounds from Lemma \ref{lem3.2} into the estimates of Lemma \ref{lem3.1}, we can absorb these contributions into $\Gamma_{b_j}^{1-C\eta}$. This yields the following refined modulation estimates.

\begin{lem}
Under the bootstrap hypotheses described in Lemma \ref{lem2.1}, the following estimates hold for all $t\in [0,T]$
\begin{equation}\label{eq*3.26}
\left|\frac{db_j}{ds_j}\right|+\left|\frac{1}{\lambda_j}\frac{d\lambda_j}{ds_j}+b_j\right|\leq C\left(\int |\partial_y \epsilon_j|^2+|\epsilon_j|^2 e^{-|y|}\right)+\Gamma_{b_j}^{1-C\eta},
\end{equation}
\begin{equation}
\left|\frac{dx_j}{ds_j}\frac{1}{\lambda_j}\right|+\left| \frac{d\widetilde \gamma_j}{ds_j}-\frac{1}{\|\Lambda Q\|_{L^2}^2}(L_+\epsilon_j^1,\Lambda^2 Q)\right|\leq \delta(\alpha)\left(\int |\partial_y \epsilon_j|^2+|\epsilon_j|^2 e^{-|y|}\right)+\Gamma_{b_j}^{1-C\eta},
\end{equation}
\end{lem}

\section{Sharp description of the log-log law}\label{s4}
In this chapter, we establish the log-log blow-up rate by combining a local virial estimate with a Lyapunov functional. 
\subsection{Local virial estimate and Lyapounov functional control}
In this subsection, we first derive a local virial estimate, which yields a lower bound for $b_j$ and consequently an upper bound for the blow-up rate. We then establish a monotonicity property for a suitably constructed Lyapunov functional, which provides an upper bound for $b_j$ and hence a lower bound for the blow-up rate.
\subsubsection{Local virial estimate}
The proof of the local virial estimate relies on the coercivity of
the quadratic form associated with the one-dimensional linearized
virial operator around $Q$. We recall the spectral property of
Merle and Rapha\"el \cite{MR2005} in the form needed below.

\begin{prop}[Spectral Property]\label{SP}
Let $Q$ be the one-dimensional ground state. Define
\begin{equation*}
\mathcal L_1=-\Delta+10yQ^3Q',
\quad
\mathcal L_2=-\Delta+2yQ^3Q'.
\end{equation*}
and the real-valued quadratic form for $\epsilon=\epsilon_1+i\epsilon_2\in H^1(\R)$:
\begin{equation*}
H(\epsilon,\epsilon)=(\mathcal{L}_1\epsilon_1,\epsilon_1)+(\mathcal{L}_2\epsilon_2,\epsilon_2).
\end{equation*}
Then there exists a universal constant $\widetilde\delta_1>0$ such that, whenever $(\epsilon_1,Q)=(\epsilon_1,\Lambda Q)=(\epsilon_1,yQ)=(\epsilon_2,\Lambda Q)=(\epsilon_2, \Lambda^2 Q)=(\epsilon_2,\nabla Q)=0$, one has
\begin{equation*}
H(\epsilon,\epsilon)\geq \widetilde\delta_1\left(\int |\nabla\epsilon|^2+|\epsilon|^2e^{-|y|}\right).
\end{equation*}
\end{prop}

Using this spectral property, we adapt the argument of Lemma 7 of
\cite{Stability} to obtain the following local virial estimate.

\begin{lem}
Under the bootstrap hypotheses described in Lemma \ref{lem2.1}, the following estimates hold for all $t\in [0,T]$
\begin{equation}\label{eq*3.28}
\frac{db_j}{ds_j}\geq \delta_1 \left(\int |\partial_y \epsilon_j|^2+|\epsilon_j|^2 e^{-|y|}\right)-\Gamma_{b_j}^{1-C\eta},
\end{equation}
where $\delta_1$ is a universal constant.
\end{lem}

\begin{proof}
We first expand \eqref{eq*3.13} and write out explicitly the quadratic terms in $\epsilon_j$. This gives
\begin{equation}\label{eq**3.13}
\begin{aligned}
&2 E(\widetilde Q_{b_j}+\epsilon_j)-H(\epsilon_j,\epsilon_j) -\widetilde H_{b_j}(\epsilon_j,\epsilon_j)+K(\epsilon_j)\\
+&(\epsilon_j^1,\Re \Lambda\Psi_{b_j})+(\epsilon_j^2,\Im \Lambda\Psi_{b_j})+(\Im G_j,\Lambda\Theta_{b_j})+(\Re G_j,\Lambda\Sigma_{b_j})\\
=&\frac{db_j}{ds_j}\left[ (\partial_{b}\Sigma_{b_j},\Lambda\Theta_{b_j})-(\partial_{b}\Theta_{b_j},\Lambda\Sigma_{b_j})+(\epsilon_j^2,\Lambda(\partial_b\Sigma_{b_j}))-(\epsilon_j^1,\Lambda(\partial_b\Theta_{b_j}))\right]\\
+&\frac{1}{\lambda_j}\frac{dx_j}{ds_j}\left[(\epsilon_j^1,\partial_y\Lambda\Theta_{b_j})-(\epsilon_j^2,\partial_y\Lambda\Sigma_{b_j})\right]+\frac{d\widetilde\gamma_j}{ds_j}\left[-(\epsilon_j^2,\Lambda\Theta_{b_j})-(\epsilon_1,\Lambda\Sigma_{b_j})\right],
\end{aligned}
\end{equation}
where
$$\widetilde H_{b_j}(\epsilon_j,\epsilon_j)=\int V_1(y)(\epsilon_j^1)^2+V_2(y)(\epsilon_j^2)^2+V_{12}(y)\epsilon_j^1\epsilon_j^2,$$
$$V_1(y)=10(\Sigma_{b_j}^3y\partial_y\Sigma_{b_j}-Q^3y\partial_y Q)+6\Theta_{b_j}^2(\Sigma_{b_j}y\partial_y \Sigma_{b_j}-\Sigma_{b_j}^2)+2\Theta_{b_j}y\partial_y\Theta_{b_j}(\Theta_{b_j}^2+3\Sigma_{b_j}^2),$$
$$V_2(y)=2(\Sigma_{b_j}^3y\Sigma_{b_j}-Q^3y\partial_y Q)+6\Theta_{b_j}^2(\Sigma_{b_j}y\partial_y\Sigma_{b_j}-\Sigma_{b_j}^2)+2\Theta_{b_j}y\partial_y\Theta_{b_j}(5\Theta_{b_j}^2+3\Sigma_{b_j}^2),$$
$$V_{12}(y)=4\Theta_{b_j}(3\Sigma_{b_j}\Theta_{b_j}y\partial_y\Theta_{b_j}+3\Sigma^2_{b_j}y\partial_y\Sigma_{b_j}+\Theta_{b_j}^2y\partial_y \Sigma_{b_j})+4\partial_y\Theta_{b_j}(y\Sigma_{b_j}^3),$$
and $K(\epsilon_j)=\frac{1}{3}\int \widetilde F(\epsilon_j)-(\widetilde R_1(\epsilon_j),\Lambda\Sigma_{b_j})-(\widetilde R_2(\epsilon_j),\Lambda\Theta_{b_j})$, $\widetilde R(\epsilon_j)=\widetilde R_1(\epsilon_j)+i\widetilde R_2(\epsilon_j)$ collects the terms of order at least three in $R(\epsilon_j)$.
The coercivity estimate obtained from the spectral properties of the linearized operator yields
\begin{equation}\label{eq*3.29}
H(\epsilon_j,\epsilon_j)\geq \widetilde \delta_1 \left(\int |\partial_y \epsilon_j|^2+|\epsilon_j|^2 e^{-|y|}\right),
\end{equation}
where $\widetilde \delta_1$ is a universal positive constant. Substituting the modulation estimates \eqref{eq*3.20} and \eqref{eq*3.21}, together with the coercivity bound \eqref{eq*3.29}, into \eqref{eq**3.13}, we obtain the desired estimate \eqref{eq*3.28}.

\end{proof}

\subsubsection{Lyapounov functional control}
We next recall the notation and estimates for the Lyapounov functional introduced in \cite{Lower} that will be used in the subsequent analysis.

Let $\eta>0$ be the small parameter introduced in Proposition \ref{prop1.2}, and set $a=C_1\eta$ and $A(b)=e^{a\pi/b}$, where $C_1$ is a universal constant. Under the bootstrap hypotheses, we have  $\Gamma_{b_j}^{-\frac{a}{2}}\leq A(b_j)\leq \Gamma_{b_j}^{-\frac{3a}{2}}$. Let $\chi(y)=\begin{cases}1,\quad|y|\leq 1,\\0,\quad|y|\geq 2\end{cases}$ be a smooth cut-off function and define $\chi_{A(b)}(y)=\chi(\frac{y}{A(b)})$. Then we set $\widetilde \zeta_b=\chi_{A(b)}\zeta_b$. Finally, we take $\alpha$ sufficiently small, depending only on $\eta$, so that the following estimates hold.


\begin{lem}[Analogue of Lemma 6 in \cite{Lower}]
Under bootstrap hypotheses described in Lemma \ref{lem2.1}, the following estimates hold for all $t\in [0,T]$ for some universal constant $\delta_2$:
\begin{equation}\label{e3.49}
\frac{df_1^j}{ds_j}\geq \delta_2\left(\int_{\R} |\partial_y\widetilde\epsilon_j|^2+|\widetilde\epsilon_j|^2e^{-|y|}\right)+C\Gamma_{b_j}-CE(\widetilde Q_{b_j}+\epsilon_j)-\frac{1}{\delta_2}\int_{A(b_j)}^{2A(b_j)}|\epsilon_j|^2,
\end{equation}
where $\widetilde\epsilon_j=\epsilon_j-\widetilde\zeta_{b_j}$ and
$$f_1^j(s_j)=\frac{b_j}{4}\|y\widetilde Q_{b_j}\|_2^2+\frac{1}{2}\Im\left(\int_{\R} y\partial_y\widetilde\zeta_{b_j}\overline{\widetilde\zeta_{b_j}}\right)+(\epsilon_j^2,\Re\Lambda\widetilde\zeta_{b_j})-(\epsilon_j^1,\Im \Lambda\widetilde\zeta_{b_j}).$$
\end{lem}

\begin{proof}
Following the proof of Lemma 6 in \cite{Lower}, we take the inner product of \eqref{eq*3.10} with $\Lambda\Sigma_{b_j}+\Lambda\Re\widetilde\zeta_{b_j}$ and of \eqref{eq*3.9} with $-\Lambda\Theta_{b_j}-\Lambda\Im\widetilde\zeta_{b_j}$. Adding the resulting identities yields an analogue of (4.8) in \cite{Lower} with two additional terms $-(\Im G_j,\Lambda\Theta_{b_j}+\Lambda\Im\widetilde\zeta_{b_j})+(\Re G_j,\Lambda\Sigma_{b_j}+\Lambda\Re \widetilde\zeta_{b_j})$ in the right-hand side. Each of these additional terms is bounded by $\lambda_j^{\frac{1}{2}}$ and is therefore negligible compared with $\Gamma_{b_j}$. We can consequently follow the argument in \cite{Lower}, with one modification: the energy term $\lambda^2E_0$ is replaced by $E(\widetilde Q_{b_j}+\epsilon_j)$, since the energy of the localized solution is not conserved along the evolution. This yields $\eqref{e3.49}$.
\end{proof}

Next, we introduce a smooth, nonnegative radial cut-off function $\phi(r)$
satisfying
$$\phi(r)=\begin{cases}0,\quad&r\leq\frac{1}{2},\\1,\quad &r\geq 3,\\ \frac{1}{4}\leq \phi'(r)\leq \frac{1}{2},\;&1\leq r\leq 2,\end{cases}$$
and define $\phi_{A_j}(s_j,r)=\phi(\frac{r}{A(b_j(s_j))})$. An argument analogous to the one used in Lemma 7 of \cite{Lower} then gives the following estimate.

\begin{lem}[Analogue of Lemma 7 in \cite{Lower}]
Under bootstrap hypotheses described in Lemma \ref{lem2.1}, the following estimates hold for all $t\in [0,T]$:
\begin{equation*}
\frac{d\left(\int\phi_{A_j}|\epsilon_j|^2\right)}{ds_j}\geq \frac{400}{b_j}\int_{A(b_j)}^{2A(b_j)}|\epsilon_j|^2-\frac{C}{b_j^2}E(\widetilde Q_{b_j}+\epsilon_j)-\Gamma_{b_j}^{1+z_0}-\Gamma_{b_j}\int|\partial_y\epsilon_j|^2.
\end{equation*}
\end{lem}

\begin{proof}
The proof follows the same argument as that of Lemma 7 in \cite{Lower}, with two modifications. First, the energy term $\lambda^2E_0$ is replaced by $E(\widetilde Q_{b_j}+\epsilon_j)$. Second, compared with (4.22) in \cite{Lower}, the right-hand side of the corresponding identity in our setting contains two additional terms: $-(\Im G_j,\phi_{A_j}\epsilon_j^1)+(\Re G_j,\phi_{A_j}\epsilon_j^2)$. These two terms are both negligible by the bounds established above, so the argument yields the stated estimate.
\end{proof}

To establish an analogue of Proposition 4 in \cite{Lower}, we first derive an estimate for the time variation of the one-dimensional localized mass.

\begin{lem}\label{l3.12}
Under bootstrap hypotheses described in Lemma \ref{lem2.1}, the following estimates hold for all $t\in [0,T]$:
\begin{equation}\label{e3.50}
\frac{d}{dt}\left(\int_{\R}|u_j|^2\right)\lesssim \left(\frac{1}{\lambda_1}\right)^{\frac{3}{2}}.
\end{equation}
\end{lem}

\begin{proof}
Differentiating the localized mass and integrating by parts, we obtain
\begin{equation*}
\begin{aligned}
\frac{1}{2}\frac{d}{dt}\left(\int_{\R}|u_j|^2\right)=&\frac{1}{2}\frac{d}{dt}\left(\int_{\R}\widetilde\chi_1^2(y-x_j)|u(y)|^2\,dy\right)\\
=&-\int_{\R}\frac{1}{\lambda_j}\left(\frac{1}{\lambda_j}\frac{dx_j}{ds_j}\right)\partial_y\widetilde\chi_1\widetilde\chi_1|u(y)|^2\,dy+\Im\left(\int_{\R}\partial_y\widetilde\chi_1\widetilde\chi_1(\partial_y u\bar u)(y)\,dy\right)\\
&-\Im\left(\int_R \widetilde\chi_1^2\frac{2}{y}(\partial_y u\bar u)(y)\,dy\right)\\
&\lesssim \left(\frac{1}{\lambda_1}\right)+\left(\frac{1}{\lambda_1}\right)^{1+\frac{\delta}{3}}+\left(\frac{1}{\lambda_1}\right)^{1+\frac{\delta}{3}}\lesssim \left(\frac{1}{\lambda_1}\right)^{\frac{3}{2}},
\end{aligned}
\end{equation*}
where in the last line we use the support property $\supp \widetilde\chi_1(y-x_j)\subseteq [\frac{1}{4},2000]$, the modulation estimate $\left|\frac{1}{\lambda_j}\frac{dx_j}{ds_j}\right|\lesssim 1$ and bootstrap hypothesis \eqref{eq2.25}.
\end{proof}

With the localized mass estimate established above, we can now derive the desired monotonicity formula for the Lyapounov functional.

\begin{lem}[Analogue of Proposition 4 in \cite{Lower}]
Under bootstrap hypotheses described in Lemma \ref{lem2.1}, the following estimates hold for all $t\in [0,T]$:
\begin{equation}\label{e3.51}
\frac{d\mathcal{J}_j}{ds_j}\leq -Cb_j\left(\Gamma_{b_j}+\int|\partial_y\widetilde\epsilon_j|^2+|\widetilde\epsilon_j|^2e^{-|y|}+\int_{A(b_j)}^{2A(b_j)}|\epsilon_j|^2\right),
\end{equation}
where
\begin{align*}
\mathcal{J}_j=&\left(\int |\widetilde Q_{b_j}|^2-|Q|^2\right)+2(\epsilon_j^1,\Sigma_{b_j})+2(\epsilon_j^2,\Theta_{b_j})+\int(1-\phi_{A_j})|\epsilon_j|^2\\
&-\frac{\delta_2}{800}\left[b_j\widetilde f_1(b_j)-\int_0^{b_j}\widetilde f_1(v)\,dv+b_j((\epsilon_j^2,\Lambda\Re\widetilde\zeta_{b_j})-(\epsilon_j^1,\Lambda\Im\widetilde\zeta_{b_j}))\right],
\end{align*}
and
$$\widetilde f_1(b)=\frac{b}{4}\|y\widetilde Q_{b}\|_2^2+\frac{1}{2}\Im\left(\int y\partial_y\widetilde\zeta_b\overline{\widetilde\zeta_b}\right).$$
\end{lem}

\begin{proof}
We first show that the contribution of the localized mass variation is negligible compared with $b_j\Gamma_{b_j}$. Indeed,  Lemma \ref{l3.12} yields
$$\frac{d}{ds_j}\left(\int|\epsilon_j|^2+|Q_{b_j}|^2+2(\epsilon_j^1,\Sigma_{b_j})+2(\epsilon_j^2,\Theta_{b_j})\right)=\lambda_j^2\frac{d}{dt}\left(\|u_j\|_2^2\right)\lesssim \lambda_j^{\frac{1}{2}}\ll b_j\Gamma_{b_j}.$$
We may therefore adapt the proof of Proposition 4 in \cite{Lower} to obtain
\begin{align*}
    \frac{d\mathcal{J}_j}{ds_j}\leq &-Cb_j\left(\Gamma_{b_j}+\int|\partial_y\widetilde\epsilon_j|^2+|\widetilde\epsilon_j|^2e^{-|y|}+\int_{A(b_j)}^{2A(b_j)}|\epsilon_j|^2-E(\widetilde Q_{b_j}+\epsilon_j)\right)\\
    +&C\frac{1}{b_j^2}E(\widetilde Q_{b_j}+\epsilon_j)
\end{align*}
The energy estimate \eqref{eq3.9} further implies $b_j E(\widetilde Q_{b_j}+\epsilon_j)+\frac{1}{b_j^2}E(\widetilde Q_{b_j}+\epsilon_j)\ll \Gamma_{b_j}^5\ll b_j\Gamma_{b_j}$ and \eqref{e3.51} follows immediately.
\end{proof}

To complete the Lyapounov functional analysis, we also need the following estimates for $\mathcal{J}_j$.

\begin{lem}
Under bootstrap hypotheses described in Lemma \ref{lem2.1}, the following estimates hold for all $t\in [0,T]$:
\begin{equation}\label{e3.52}
\mathcal{J}_j(s_j)-f_2(b_j(s_j))\begin{cases}\geq -\Gamma_{b_j}^{1-Ca}+\frac{1}{C}\left(\int |\partial_y\epsilon_j|^2+|\epsilon_j|^2e^{-|y|}\right),\\ \leq C A(b_j)^2\ln A(b_j)\left(\int |\partial_y\epsilon_j|^2+|\epsilon_j|^2e^{-|y|}\right)+\Gamma_{b_j}^{1-Ca},\end{cases}
\end{equation}
\begin{equation}\label{e3.53}
0<\frac{df_2}{db^2}\Big|_{b^2=0}<+\infty,
\end{equation}
\begin{equation}\label{e3.54}
\left|\frac{\mathcal{J}_j}{b_j^2}-C^*\right|\leq\delta(\alpha),
\end{equation}
where
$$f_2(b)=\left(\int |\widetilde Q_{b_j}|^2-|Q|^2\right)-\frac{\delta_2}{800}\left(b\widetilde f_1(b)-\int_0^b\widetilde f_1(v)\,dv\right)$$
and $C^*$ is a universal constant.
\end{lem}

\begin{proof}
The estimates \eqref{e3.52} and \eqref{e3.53} are analogues of (5.6) and (5.7) respectively in \cite{Lower}, and their proofs follow by the same arguments. The estimate \eqref{e3.54} then follows from \eqref{e3.52} and \eqref{e3.53} under the bootstrap hypotheses.

\end{proof}

\subsection{Log-log blow up}
In this subsection, we will show that under our bootstrap hypotheses each bubble $u_j$ evolves according to the log-log law independently. We first establish the following two-sided estimate for $\dfrac{1}{\lambda_j}\dfrac{d\lambda_j}{dt}$.

\begin{lem}\label{lemma4.1}
Under the bootstrap hypotheses described in Lemma \ref{lem2.1}, the following estimate holds for all $t\in[0,T]$:
\begin{equation}\label{eq4.2}
\dfrac{\pi(1-12a_2)}{\lambda_j^2 \ln|\ln\lambda_j|}\leq -\dfrac{1}{\lambda_j}\dfrac{d\lambda_j}{dt}\leq \dfrac{\pi(1+12a_2)}{\lambda_j^2 \ln|\ln\lambda_j|},\quad \forall 1\leq j\leq m.
\end{equation}
\end{lem}

\begin{proof}
Combining the local virial estimate \eqref{eq*3.28} with the bootstrap hypothesis \eqref{eq2.21} and the estimate for $\Gamma_{b_j}$ \eqref{eq1.10}, we obtain
\begin{equation}\label{eq4.3}
b_j(1-3a_2)\leq -\dfrac{1}{\lambda_j}\dfrac{d\lambda_j}{ds_j}\leq b_j(1+3a_2),\quad \forall 1\leq j\leq m.
\end{equation}

Substituting the bootstrap hypothesis  \eqref{eq2.19} into \eqref{eq4.3}, we obtain
\begin{equation}
\dfrac{\pi(1-7a_2)(1-3a_2)}{ \ln|\ln\lambda_j|}\leq -\dfrac{1}{\lambda_j}\dfrac{d\lambda_j}{ds_j}\leq \dfrac{\pi(1+7a_2)(1+3a_2)}{\ln|\ln\lambda_j|},\quad \forall 1\leq j\leq m,
\end{equation}
which immediately implies \eqref{eq4.2}.
\end{proof}

We next translate the above estimate into a two-sided estimate for the evolution of $\lambda_j^2\ln|\ln\lambda_j|$.

\begin{lem}\label{lem4.2}
Under the bootstrap hypotheses described in Lemma \ref{lem2.1}, the following estimate holds for all $t\in[0,T]$:
\begin{equation}\label{eq4.5}
-2\pi(1+18a_2)\leq \frac{d}{dt}(\lambda_j^2\ln|\ln\lambda_j|)\leq -2\pi(1-18a_2),\quad \forall 1\leq j\leq m.
\end{equation}
\end{lem}

\begin{proof}
Direct computation gives
\begin{equation*}
\dfrac{d}{dt}\left(\lambda_j^2 \ln|\ln\lambda_j|\right)=-\dfrac{1}{\lambda_j}\dfrac{d\lambda_j}{ds_j}\left(\dfrac{1}{\ln \lambda_j}-2\ln|\ln \lambda_j|\right).
\end{equation*}
Choosing $\alpha$ small enough, we can neglect the contribution of the term involving $1/\ln\lambda_j$ and obtain
\begin{equation*}
2(1+3a_2)\frac{1}{\lambda_j}\frac{d\lambda_j}{ds_j}\ln|\ln\lambda_j|\leq \frac{d}{dt}(\lambda_j^2\ln|\ln \lambda_j|)\leq 2(1-3a_2)\frac{1}{\lambda_j}\frac{d\lambda_j}{ds_j}\ln|\ln\lambda_j|.
\end{equation*}
The desired estimate \eqref{eq4.5} now follows from \eqref{eq4.2}.
\end{proof}

\section{Estimates for higher order derivatives away from the blow up rings}\label{s5}

In this section, we establish the higher-order regularity estimate \eqref{eq2.34} away from the blow-up rings. We begin with an integral estimate for powers of $\lambda_j^{-1}$, which remains valid under our bootstrap hypotheses. Its proof can be found in (51) of \cite{Ring}.

\begin{lem}\label{lem3.4}
Under bootstrap hypotheses described in Lemma \ref{lem2.1}, we have the following control for any $T<T^{++}$ and any $1\leq j\leq m$:
\begin{equation}\label{eq3.15}
\int_0^T \left(\frac{1}{\lambda_j(\tau)}\right)^\mu \,d\tau\leq 
\begin{cases}C_\mu, \quad &\forall 0\leq \mu <2,\\ \frac{|\ln\lambda_j(T)|^{101}}{\lambda_j(T)^{\mu-2}},\quad &\forall \mu\geq 2.\end{cases}
\end{equation}
\end{lem}

We now split the region $E\triangleq \{x\in \R^3:\min\limits_{1\leq j\leq m} ||x|-x_{j,0}|\geq \frac{1}{2}\}$ into two parts: $E_1\triangleq E\cap \{|x|\geq\frac{1}{4}\}$ and $E_2\triangleq E\cap \{|x|\leq\frac{3}{8}\}=\{|x|\leq\frac{3}{8}\}$. Since the estimate in $E_2$, which lies near the origin, can be established more directly, we treat this region first.
First we handle the simple part $E_2$.

\begin{lem}
Under bootstrap hypotheses described in Lemma \ref{lem2.1}, the following estimate holds for all $t\in[0,T]$:
\begin{equation}
\|u\|_{H^{\frac{3}{2}}(E_2)}\lesssim \left(\frac{1}{\lambda_1}\right)^{\frac{39}{10}\delta}.
\end{equation}
\end{lem}

\begin{proof}
Define a smooth cut-off function $\chi(x)=\begin{cases}0\, &|x|\geq \frac{1}{2}\\ 1\, &|x|\leq \frac{3}{8}\end{cases}$ in $\R^3$ and set $v=\chi u$. Then $v$ satisfies the following equation:
\begin{equation*}
i\partial_t v+\Delta v=\Delta\chi u+2\nabla\chi\nabla u-\chi|u|^4u-\chi|u|^2u.
\end{equation*}
Direct computation shows that
\begin{equation*}
\begin{aligned}
\frac{1}{2}\frac{d}{dt}\left\|\nabla^{\frac{3}{2}}v\right\|^2_{L^2(\R^3)}=&\Im \left(\int_{\R^3}\nabla^{\frac{3}{2}}(\Delta\chi u+2\nabla\chi\nabla u-\chi|u|^4u-\chi|u|^2u)\nabla^{\frac{3}{2}}\bar v\right)\\
\lesssim& \int_{|x|\leq \frac{1}{2}}|\nabla^{\frac{3}{2}}u||\nabla^{\frac{5}{2}}u|+|\nabla^{\frac{3}{2}}u|^2|u|^4\\
\lesssim& \|u\|_{H^{\frac{3}{2}}(|x|\leq \frac{1}{2})}\|u\|^{\frac{1}{3}}_{H^{\frac{3}{2}}(|x|\leq \frac{1}{2})}\|u\|^{\frac{2}{3}}_{H^{3}(|x|\leq \frac{1}{2})}\\
+&\|u\|^2_{H^{\frac{3}{2}}(|x|\leq \frac{1}{2})}\|u\|^4_{H^{\frac{3}{2}^+}(|x|\leq \frac{1}{2})}\\
\lesssim& \left(\frac{1}{\lambda_1}\right)^{2+6\delta}+\left(\frac{1}{\lambda_1}\right)^{100\delta}\\
\lesssim& \left(\frac{1}{\lambda_1}\right)^{2+6\delta}.
\end{aligned}
\end{equation*}
Integrating this differential estimate in time and applying \eqref{eq3.15}, we obtain the desired $H^{3/2}$ bound, which completes the proof.
\end{proof}

We now turn to the more delicate region $E_1$. Fix a universal integer $L=L(\delta)$ and choose a sequence $\frac{1}{2}=s_1< s_2<\cdots< s_L <\frac{3-\delta}{2+\delta}$ satisfying the recursive relation:
$$s_n=\frac{3-\delta}{3+\delta}+\frac{1}{3+\delta}s_{n-1},\quad \forall 2\leq n \leq L,$$
and require $s_L\geq \frac{3}{2}-\frac{3}{2}\delta$. We also introduce a sequence of universal constants $\frac{1}{250}=a_0<b_0<\cdots<a_L<b_L=\frac{1}{10}$ and smooth cut-off functions $\chi_k$ satisfying
$$\chi_k(x)=\begin{cases} 0 \, &|x|\leq \frac{1}{8} \,\text{or} \,\min\limits_{1\leq j\leq m}||x|-x_{j,0}|\leq a_k\\ 1 \,&|x|\geq \frac{1}{4}\,\text{and} \,\min\limits_{1\leq j\leq m}||x|-x_{j,0}|\geq b_k\end{cases},\quad\forall 0\leq k \leq L.$$

For $ 0\leq k\leq L$, set $v_k=\chi_k u$. Then $v_k$ satisfy
\begin{equation*}
i\partial_t v_k +\Delta v_k = 2\nabla\chi_k\nabla v_{k-1}+\Delta\chi_k v_{k-1}-|{v_{k-1}}|^4v_k-|v_{k-1}|^2 v_k,\quad \forall 1\leq k \leq L.
\end{equation*}

Our strategy is to establish the uniform bounds $\|v_k\|_{H^{s_k}}\lesssim1$ by induction and then use interpolation at the final stage to obtain the estimate  $\|v_L\|_{H^{\frac{3}{2}}}\lesssim \left(\frac{1}{\lambda_1}\right)^{\frac{39}{10}\delta}$.

\begin{lem}
Under bootstrap hypotheses described in Lemma \ref{lem2.1}, the following estimate holds for all $t\in[0,T]$:
\begin{equation}
\|v_L\|_{H^{\frac{3}{2}}}\lesssim \left(\frac{1}{\lambda_1}\right)^{\frac{39}{10}\delta}.
\end{equation}
\end{lem}

\begin{proof}
We begin with an integrated $H^1$ estimate for $v_0$. The following bound is established in Lemma 5.12 of \cite{Fan}:
\begin{equation}\label{eq3.20}
\int_0^t \|v_0\|^2_{H_1}\lesssim 1.
\end{equation}

We next establish the first uniform Sobolev bound, namely
\begin{equation}\label{eq3.21}
\|v_1\|_{H^{s_1}}\lesssim 1.
\end{equation}
For any $t\in [0,T]$, we divide $[0,t]$ into $J$ disjoint intervals $\bigcup\limits_{k=1}^J [\tau_{k-1},\tau_k]$ such that
$$\int_{\tau_{k-1}}^{\tau_k} \|v_0\|^2_{H^1}\,d\tau \leq \epsilon,\quad1\leq k \leq J,$$
where $\epsilon$ is a universal constant that will be chosen later. The integrated bound \eqref{eq3.20} then ensures that the number of intervals is uniformly bounded
Applying Duhamel's formula and the Strichartz estimates, we obtain, for every $t'\in[\tau_{k-1},\tau_k]$,
\begin{equation}\label{eq3.22}
\begin{aligned}
\|v_1(t')-v_1(\tau_{k-1})\|_{H^{s_1}}\lesssim & 1+\int_0^T \|v_0\|_{H^{\frac{3}{2}}}+\int_0^T \||v_0|^2 v_1\|_{H^{\frac{1}{2}}} \\
+&\left\| \int_{\tau_{k-1}}^{t'} e^{i(t'-\tau)}\nabla^{\frac{1}{2}}\left(|v_0|^4v_1\right)\,d\tau \right\|_{L^2}\\
\lesssim & 1+ \int_0^T \||v_0|^2 v_1\|_{H^{\frac{1}{2}}} + \left\| |\nabla^{\frac{1}{2}}v_0| |v_0|^3 |v_1|\right\|_{L^1([\tau_{k-1},\tau_k],L^2)}\\
+& \left\| |v_0|^4 |\nabla^{\frac{1}{2}}v_1|\right\|_{L^1([\tau_{k-1},\tau_k],L^2)}.
\end{aligned}
\end{equation}
Since $\supp v_j\subseteq \{|x|\geq \frac{1}{250}\}$, we may continue to use the one-dimensional Sobolev embeddings employed above. Consequently,
\begin{equation}\label{eq3.23}
\begin{aligned}
\int_0^T \||v_0|^2 v_1\|_{H^{\frac{1}{2}}} \lesssim & \int_0^T \|v_0\|_{L^\infty}^2\|v_1\|_{H^{\frac{1}{2}}}+\|v_0\|_{H^{\frac{1}{2}}}\|v_0\|_{L^\infty}\|v_1\|_{L^\infty}\\
\lesssim & \int_0^T \|v_0\|^2_{H^{\frac{1}{2}}}\|v_1\|_{H^{\frac{1}{2}}}\\
\lesssim & \int_0^T (\frac{1}{\lambda_1})^{\frac{3}{2}}\\
\lesssim & 1
\end{aligned}
\end{equation}
and
\begin{equation}\label{eq3.24}
\begin{aligned}
&\left\| |\nabla^{\frac{1}{2}}v_0| |v_0|^3 |v_1|\right\|_{L^1([\tau_{k-1},\tau_k],L^2)}+ \left\| |v_0|^4 |\nabla^{\frac{1}{2}}v_1|\right\|_{L^1([\tau_{k-1},\tau_k],L^2)}\\
\lesssim & \int_{\tau_{k-1}}^{\tau_k}\|\nabla^{\frac{1}{2}}v_0\|_{L^2}\|v_0\|_{L^\infty}^3\|v_1\|_{L^\infty}+\|\nabla^{\frac{1}{2}}v_1\|_{L^2}\|v_0\|^4_{L^\infty}\,d\tau\\
\lesssim & \left( \sup\limits_{\tau\in[\tau_{k-1},\tau_k]}\|v_1(\tau)\|_{H^{\frac{1}{2}}}\right)\left(\int_{\tau_{k-1}}^{\tau_k} \|v_0\|^4_{H^{\frac{1}{2}}}\,d\tau\right)\\
\lesssim & \left( \sup\limits_{\tau\in[\tau_{k-1},\tau_k]}\|v_1(\tau)\|_{H^{\frac{1}{2}}}\right)\left(\int_{\tau_{k-1}}^{\tau_k} \|v_0\|^2_{H^1}\,d\tau\right)\\
\lesssim & \left( \sup\limits_{\tau\in[\tau_{k-1},\tau_k]}\|v_1(\tau)\|_{H^{\frac{1}{2}}}\right)\epsilon.
\end{aligned}
\end{equation}
Combining \eqref{eq3.23} and \eqref{eq3.24} with \eqref{eq3.22}, we obtain
\begin{equation}\label{eq3.25}
\|v_1(t')-v_1(\tau_{k-1})\|_{H^{\frac{1}{2}}}\leq C + C\epsilon \left( \sup\limits_{\tau\in[\tau_{k-1},\tau_k]}\|v_1(\tau)\|_{H^{\frac{1}{2}}}\right),\quad \forall t\in [\tau_{k-1}.\tau_k].
\end{equation}
Choose $\epsilon>0$ sufficiently small so that $C\epsilon\leq\frac{1}{2}$. We can then absorb the term involving $\sup\limits_{\tau\in[\tau_{k-1},\tau_k]}\|v_1(\tau)\|_{H^{\frac{1}{2}}}$ into the left-hand side, which yields
\begin{equation}\label{eq3.26}
\sup\limits_{\tau\in[\tau_{k-1},\tau_k]}\|v_1(\tau)\|_{H^{\frac{1}{2}}}\leq C+3 \|v_1(\tau_{k-1})\|_{H^{\frac{1}{2}}},\quad \forall 1\leq k \leq J.
\end{equation}
Recall $J\sim 1$, we conclude $\|v_1\|_{H^{\frac{1}{2}}}\lesssim 1$.

We now carry out the induction step. Let $2\leq n\leq L$ and suppose $\|v_{n-1}\|_{H^{s_{n-1}}}\lesssim 1$. We aim to prove that $\|v_n\|_{H^{s_n}}\lesssim 1$.

Interpolation between $\|v_{n-1}\|_{H^{s_{n-1}}}\lesssim 1$ and $\|v_{n-1}\|_{H^3}\lesssim (\frac{1}{\lambda_1})^{3+\delta}$ gives
\begin{equation*}
\|v_{n-1}\|_{H^{s_n+1}}\lesssim \|v_{n-1}\|_{H^3}^{\frac{s_n+1-s_{n-1}}{3-s_{n-1}}}\|v_{n-1}\|_{H^{s_{n-1}}}^{\frac{2-s_n}{3-s_{n-1}}}\lesssim \left(\frac{1}{\lambda_1}\right)^{2-\frac{s_{n-1}\delta}{3-s_{n-1}}}.
\end{equation*}
The preceding estimate, together with the integral bound \eqref{eq3.15}, gives $\int_0^T|v_{n-1}|_{H^{s_n+1}}\,dt\lesssim 1$. Applying Duhamel's formula once more and using the one-dimensional Sobolev embeddings, we obtain
\begin{equation*}
\begin{aligned}
\|v_n\|_{H^{s_n}}\lesssim & \int_0^T \|v_{n-1}\|_{H^{s_n+1}}+\||v_{n-1}|^2v_n\|_{H^{s_n}}+\||v_{n-1}|^4v_n\|_{H^{s_n}}\\
\lesssim &1+\int_0^T \|v_{n-1}\|_{H^{s_n}}\|v_{n-1}\|^3_{H^{\frac{1}{2}}}\|v_n\|_{H^{\frac{1}{2}}}\\
\lesssim &1+\int_0^T \|v_{n-1}\|_{H^{s_n}}\\
\lesssim &1.
\end{aligned}
\end{equation*}

Finally, since $s_L\geq\frac32-\frac32\delta$, we interpolate between the established bound $\|v_L\|_{H^{\frac{3}{2}-\frac{3}{2}\delta}}\lesssim 1$ and bootstrap hypothesis $\|v_L\|_{H^3}\lesssim \left(\frac{1}{\lambda_1}\right)^{3+\delta}$. This yields

$$\|v_L\|_{H^{\frac{3}{2}}}\lesssim \left(\frac{1}{\lambda_1}\right)^{\frac{\delta(3+\delta)}{1+\delta}}\leq \left(\frac{1}{\lambda_1}\right)^{\frac{39}{10}\delta}.$$

\end{proof}

\section{End of Theorem \ref{thm1.1}}\label{s6}
In this section, we complete the proof of Theorem \ref{thm1.1}. We first establish all the improved bootstrap estimates in Lemma \ref{lem2.1}, except for \eqref{eq2.34}, which was proved in Section 5. We then adjust the initial data and apply a topological argument to complete the proof of our main theorem. Finally, we explain why the exact log-log blow-up law still holds in our setting.

\subsection{Bootstrap estimates except \eqref{eq2.34}}\label{sub6.1}
In this subsection, we combine the modulation estimates from Section 3, the virial and Lyapounov estimates from Section 4, and the outside regularity from Section 5 to close the remaining bootstrap estimates.
\subsubsection{Proof of \eqref{eq2.28}}
Clearly, it suffices to show that the left-hand side of \eqref{eq2.28} can be bounded by $C\alpha$. First, initial conditions \eqref{eq2.8}, $s_{j,0}=e^{\frac{(1-a_1)\pi}{b_{j,0}}}$ and bootstrap hypothesis \eqref{eq2.20} imply
$$0<b_j\leq \frac{10\pi}{\ln s_j}\leq\frac{10\pi}{\ln s_{j,0}}\lesssim b_{j,0}\leq \alpha.$$
Consequently, the bootstrap hypothesis \eqref{eq2.21} gives
$$0\leq \int|\epsilon_j|^2 \leq \Gamma_{b_j}^{\frac{3}{4}}\ll b_j^2\leq \alpha^2.$$
To control $\|\epsilon_j\|_2^2$, we invoke the slow variation estimate for the localized mass established in Lemma \ref{l3.12}. We first combine  \eqref{eq1.12} with the bootstrap hypothesis \eqref{eq2.21} to obtain
\begin{align*}
\big| \|\widetilde Q_{b_j}+\epsilon_j\|_2^2-\|\epsilon_j\|_2^2-\|Q\|_2^2\big|\lesssim& b_j^2+|(\epsilon_j^1,\Sigma_{b_j})|+|(\epsilon_j^2,\Theta_{b_j})|
\\
\lesssim&  b_j^2+\left(\int |\partial_y \epsilon_j|^2+|\epsilon_j|^2e^{-|y|}\right)^{\frac{1}{2}}\\
\lesssim& \alpha^2
\end{align*}
for all $t\in[0,T]$. At the initial time, \eqref{eq2.7} gives $\|\epsilon_{j,0}\|_2^2\lesssim \alpha^2$. Applying Lemma \ref{l3.12}, together with \eqref{eq3.15}, we therefore obtain the desired bound $\|\epsilon_j\|_{L^2}^2\lesssim \alpha^2$

\subsubsection{Proof of \eqref{eq2.30}}\label{ss3.4.3}
We prove the lower and upper bounds in \eqref{eq2.30} separately. We begin with the lower bound. By the local virial estimate \eqref{eq*3.28} and the exponential bounds for $\Gamma_b$ \eqref{eq1.10}, we have
\begin{equation*}
\frac{db_j}{ds_j}\geq -\Gamma_{b_j}^{1-C\eta}\geq - e^{\frac{-\pi(1-C\eta)^2}{b_j}}\geq -e^{\frac{-\pi(1-2C\eta)}{b_j}}.
\end{equation*}
Differentiating $e^{\frac{\pi(1-4C\eta)}{b_j}}$ with respect to $s_j$ and using the preceding bound, we obtain
\begin{equation*}
\frac{de^{\frac{\pi(1-4C\eta)}{b_j}}}{ds_j}=-\pi(1-C\eta)\frac{1}{b_j^2}e^{\frac{\pi(1-4C\eta)}{b_j}}\frac{db_j}{ds_j}\leq \pi\frac{1}{b_j^2}e^{\frac{-2\pi C\eta}{b_j}}\leq 1.
\end{equation*}
Integrating this inequality from $s_{j,0}$ to $s_j$, we deduce that
\begin{equation*}
e^{\frac{\pi(1-4C\eta)}{b_j}}\leq s_j-s_{j,0}+e^{\frac{\pi(1-4C\eta)}{b_{j,0}}}=s_j-s_{j,0}+s_{j,0}^{\frac{1-4C\eta}{1-a_1}}\leq 2 s_j^{\frac{1}{1-a_1}}=2s_j^{\frac{1}{1-C_0\eta}}\leq s_j^{\frac{1}{1-2C_0\eta}},
\end{equation*}
where in the last step we further require $\alpha$ smaller than a constant depending only on $\eta$. Then further requiring $C_0>2C$ yields
\begin{equation*}
b_j\geq \frac{\pi(1-4C\eta)(1-2C_0\eta)}{\ln s_j}\geq \frac{\pi(1-2C_0\eta)(1-2C_0\eta)}{\ln s_j}\geq \frac{\pi(1-4C_0\eta)}{\ln s_j}=\frac{\pi(1-4a_1)}{\ln s_j}.
\end{equation*}

We next establish the upper bound for $b_j$.
Combining the exponential bounds for $\Gamma_b$ \eqref{eq1.10}, the Lyapounov  estimates \eqref{e3.51} and \eqref{e3.54}, we find that, provided $\alpha$ is sufficiently small depending only on $\eta$, there holds $\Gamma_{b_j}\geq e^{\frac{-\pi(1+C\eta)}{b_j}}$, $\frac{d\mathcal{J}_j}{ds_j}\leq -Cb_j\Gamma_{b_j}$ and $C^*\left(\frac{1+2C\eta}{1+3C\eta}\right)^2\leq \frac{\mathcal{J}_j}{b_j^2}\leq C^*\left(\frac{1+2C\eta}{1+1.5C\eta}\right)^2$ for the same large enough universal constant $C$. Set $g_j=\sqrt{J_j}$. Differentiating $e^{\frac{\pi(1+2C\eta)\sqrt {C^*}}{g_j}}$ with respect to $s_j$ and using the preceding estimates, we obtain
\begin{equation*}
\frac{de^{\frac{\pi(1+2C\eta)\sqrt {C^*}}{g_j}}}{ds_j}=\frac{-\pi(1+2C\eta)\sqrt{C^*}}{2g_j^3}\frac{d\mathcal{J}_j}{ds_j}e^{\frac{\pi(1+2C\eta)\sqrt{C^*}}{g_j}}\geq \frac{\pi(1+2C\eta)\sqrt{C^*} Cb_j}{2g_j^3}e^{\frac{0.5\pi C\eta}{b_j}}\geq 1,
\end{equation*}
where in the last step we again further require $\alpha$ smaller than a constant depending only on $\eta$. We now choose $C_0\geq\frac34 C$. The comparison estimates for $\mathcal J_j$ then imply
\begin{equation*}
e^{\frac{\pi(1+4a_1)}{b_j}}\geq e^{\frac{\pi(1+3C\eta)}{b_j}}\geq e^{\frac{\pi(1+2C\eta)\sqrt{C^*}}{g_j}}\geq s_j-s_{j,0}+s_{j,0}^{\frac{1+1.5C\eta}{1-a_1}}\geq s_j.
\end{equation*}

\subsubsection{Proof of (\ref{eq2.29})}
In view of $\eqref{eq2.30}$, it remains to prove that $s_j^{\frac{1-6a_2}{1-4a_1}}\leq -\ln \lambda_j \leq s_j^{\frac{1+6a_2}{1+4a_1}}$.
Recall that $a_1=C_0\eta$ can be made arbitrarily small by choosing $\eta$ sufficiently small, whereas $a_2\geq\frac{1}{200}$ is bounded away from zero.

The estimates \eqref{eq1.10}, \eqref{eq2.21} and \eqref{eq*3.26}  yield $\frac{2}{3}b_j\leq \frac{d(-\ln \lambda_j)}{ds_j}\leq \frac{4}{3}b_j$.
Integrating this inequality and using \eqref{eq2.9} together with $s_{j,0}=e^{\frac{(1-a_1)\pi}{b_{j,0}}}$, we obtain the desired upper bound for $-\ln \lambda_j$:

$$-\ln \lambda_j\leq -\ln \lambda_{j,0}+\frac{4}{3}\int_{s_{j,0}}^{s_j}b_j\leq s_{j,0}^{\frac{1+a_2}{1-a_1}}+\frac{4}{3}s_j\leq s_j^{\frac{1+6a_2}{1+4a_1}},$$
where in the last step we further require $\eta$ and $\alpha$ small enough. 
For the lower bound, we again integrate the differential inequality for $-\ln\lambda_j$, this time using the lower bound for $b_j$ from \eqref{eq2.30} and \eqref{eq2.9}, this gives
\begin{align*}
-\ln \lambda_j\geq& -\ln \lambda_{j,0}+\frac{2}{3}\int_{s_{j,0}}^{s_j}b_j\\
\geq &s_{j,0}^{\frac{1-a_2}{1-a_1}}+\frac{2(1-4a_1)\pi}{3}\int_{s_{j,0}}^{s_j}\frac{1}{\ln s}\,ds\\
=&s_{j,0}^{\frac{1-a_2}{1-a_1}}+\frac{2(1-4a_1)\pi}{3}\left(\frac{s_j}{\ln s_j}-\frac{s_{j,0}}{\ln s_{j,0}}+\int_{s_{j,0}}^{s_j}\frac{1}{(\ln s)^2}\,ds\right)\\
\geq & s_{j,0}-10\frac{s_{j,0}}{\ln s_{j,0}}+\frac{s_j}{\ln s_j}\geq s_j^{\frac{1-6a_2}{1-4a_1}}.
\end{align*}

\subsubsection{Proof of \eqref{eq2.31}}
Fix $s\geq s_{j,0}$. We distinguish two cases according to the sign of $db_j/ds_j$ at $s$. if $\frac{db_j}{ds_j}(s)\leq 0$, the local virial estimate \eqref{eq*3.28} directly yields
$$\left(\int|\partial_y\epsilon_j|^2+|\epsilon_j|^2e^{-|y|}\right)\leq \frac{1}{\delta_1}\Gamma_{b_j(s)}^{1-C\eta}\leq\Gamma_{b_j(s)}^{1-3a_3},$$
where in the last step we use the fact $a_3\geq \frac{1}{200}$ and require $\eta$ and $\alpha$ small enough.

If $\frac{db_j}{ds_j}(s)>0$, then we can find $s^*\in[s_{j,0},s)$ such that 
$$b_j(s^*)<b_j(s)\text{ and }\left(\int|\partial_y\epsilon_j|^2+|\epsilon_j|^2e^{-|y|}\right)(s^*)\leq \Gamma_{b_j(s^*)}^{1-a_3}.$$
In fact if for any $s'\in(s_{j,0},s)$, $\frac{db_j}{ds_j}(s')>0$, we simply take $s^*=s_{j,0}$. Otherwise we take $s^*=\max\{ s'\in (s_{j,0},s):\frac{db_j}{ds_j}(s')\leq 0\}$. 
The monotonicity formula \eqref{e3.51} shows that $J_j(s_j)$ is nonincreasing. Combining this fact with \eqref{e3.52} and $A(b_j)\leq \Gamma_{b_j}^{-\frac{3a}{2}}$, we obtain
\begin{equation}\label{e3.55}
\begin{aligned}
&f_2(b_j(s))+\frac{1}{C}\left(\int|\partial_y\epsilon_j|^2+|\epsilon_j|^2e^{-|y|}\right)(s)\\
\leq &J_j(s)+\Gamma_{b_j(s)}^{1-Ca}\leq J_j(s^*)+\Gamma_{b_j(s)}^{1-Ca}\\
\leq & f_2(b_j(s^*))+C\left(A(b_j)^2\ln A(b_j)\left(\int|\partial_y\epsilon_j|^2+|\epsilon_j|^2e^{-|y|}\right)\right)(s^*)+\Gamma_{b_j(s^*)}^{1-Ca}+\Gamma_{b_j(s)}^{1-Ca}\\
\leq & f_2(b_j(s^*))+C\Gamma_{b_j(s^*)}^{-\frac{9a}{2}}\Gamma_{b_j(s^*)}^{1-a_3}+\Gamma_{b_j(s)}^{1-Ca}+\Gamma_{b_j(s^*)}^{1-Ca}\\
\leq &f_2(b_j(s^*))+\Gamma_{b_j(s^*)}^{1-2a_3}
\end{aligned}
\end{equation}
where in the last step we use \eqref{eq1.10}, $a=C_1\eta$ and further require $\eta$ and $\alpha$ small enough.

By \eqref{e3.53}, the function $f_2$ is increasing on $[0,b^*(\eta))$,  where $b^*(\eta)$ is a constant depending only on $\eta$. Choosing  $\alpha<b^*(\eta)$, we therefore have $f_2(b_j(s^*))\leq f_2(b_j(s))$. Substituting this inequality into \eqref{e3.55}, we conclude that 
$$\left(\int|\partial_y\epsilon_j|^2+|\epsilon_j|^2e^{-|y|}\right)(s)\leq C\Gamma_{b_j(s^*)}^{1-2a_3}\leq \Gamma_{b_j(s^*)}^{1-3a_3}.$$

\subsubsection{Proof of \eqref{eq2.32}}
By modulation estimate \eqref{eq*3.26}, bootstrap hypothesis \eqref{eq2.21}, $\lambda_j\ll \Gamma_{b_j} \ll b_j$ and $b_j>0$, it is easy to see $\lambda_j(t)$ is actually decreasing.

\subsubsection{Proof of \eqref{eq2.33}} The desired estimate follows directly from $\frac{1}{\lambda_j}\frac{dx_j}{ds_j}\lesssim 1$ and \eqref{eq3.15}.

\subsubsection{Proof of \eqref{eq2.36} and \eqref{eq2.37}}
We now prove the localized energy and momentum estimates \eqref{eq2.36} and \eqref{eq2.37}. We begin with \eqref{eq2.36}. Differentiating $E_{loc}(u(t),x_j(t))$ with respect to $t$ and using the equation for \(u\), we obtain
\begin{equation*}
\begin{aligned}
&\left|\frac{d}{dt}E_{loc}(u(t),x_j(t))\right|\\
\leq & \left|\int_\R \widetilde\chi_0(y-x_j)\frac{d}{dt}\left(\frac{1}{2}|\partial_y u|^2-\frac{1}{6}|u|^6\right)\,dy\right|+\left|\int_\R \frac{dx_j}{dt}\partial_y\widetilde\chi_0(y-x_j)\left(\frac{1}{2}|\partial_y u|^2-\frac{1}{6}|u|^6\right)\,dy\right|\\
=&\left|\Re\left(\int_\R \widetilde\chi_0\bar u_t(|u|^2u+\frac{2}{y}\partial_y u)-\partial_y\widetilde\chi_0 \partial_y u\bar u_t\right)\right|+\left|\int_\R \frac{dx_j}{dt}\partial_y \widetilde\chi_0(y-x_j)\left(\frac{1}{2}|\partial_y u|^2-\frac{1}{6}|u|^6\right)\right|\\
\lesssim & \int_\R \widetilde\chi_0|u_t|(|u|^3+|\partial_y u|)+\int_\R |\partial_y\widetilde\chi_0|\left(|\frac{dx_j}{dt}|(|\partial_y u|^2+|u|^6)+|\partial_y u|(|\partial_y^2u|+|u|^5)\right)\\
\triangleq & A_1+A_2.
\end{aligned}
\end{equation*}
The support property $\supp \widetilde\chi_0(y-x_j)\subseteq [\frac{1}{4},2000]$ allows us to apply the bootstrap estimate \eqref{eq2.25} to the preceding expression. For the first term $A_1$, we have
\begin{equation}\label{eq3.35}
A_1\lesssim \int_{\frac{1}{4}}^{2000}(|\partial_y^2 u|+|u|^5)(|u|^3+|\partial_y u|)\,dy\lesssim \left(\frac{1}{\lambda_1}\right)^{3+\delta}.
\end{equation}
For the second term $A_2$, since $\supp \partial_y\widetilde\chi_0(y-x_j)\subseteq\{y\geq\frac{1}{4}:\min\limits_{1\leq j\leq m}|y-x_{j,0}|\geq\frac{1}{2}\}$, We may therefore apply the bootstrap hypothesis \eqref{eq2.24} to obtain
\begin{equation}\label{eq3.36}
\begin{aligned}
A_2\lesssim & \int_\R |\partial_y \widetilde \chi_0|\left(\frac{1}{\lambda_1}\right)(|\partial_y u|^2+|u|^6)+|\partial_y\widetilde\chi_0||\partial_y u|(|\partial_y^2 u|+|u|^5)\,dy\\
\lesssim & \left(\frac{1}{\lambda_1}\right)^{1+100\delta}+\left(\frac{1}{\lambda_1}\right)^{1+3\delta+\frac{8}{3}\delta}+\left(\frac{1}{\lambda_1}\right)^{100\delta}\\
\lesssim & \left(\frac{1}{\lambda_1}\right)^{1+100\delta},
\end{aligned}
\end{equation}
where in the first step we use the fact $\frac{1}{\lambda_j}\frac{dx_j}{ds_j}\lesssim 1$. Now combining \eqref{eq3.35} and \eqref{eq3.36}, we obtain 
$$\left|\frac{d}{dt}E_{loc}(u(t),x_j(t))\right|\lesssim \left(\frac{1}{\lambda_1}\right)^{3+\delta}.$$
Integrating this estimate in time and using \eqref{eq3.15}, we conclude \eqref{eq2.36}.

The proof of \eqref{eq2.37} is analogous. Differentiating $P_{loc}(u(t),x_j(t))$ and applying the same localization argument, we obtain
\begin{equation}
\begin{aligned}
&\left|\frac{d}{dt}P_{loc}(u(t),x_j(t))\right|\\
\leq & 2\left|\Im \left(\int_\R \widetilde\chi_0(y-x_j)\partial_y u \bar u_t\right)\right|+\left|\int_\R \partial_y \widetilde\chi_0(y-x_j)u_t \bar u\right|+\left|\int_\R \partial_y\widetilde\chi_0(y-x_j)\frac{dx_j}{dt}\partial_y u\bar u\right|\\
\leq & \left|\int_\R \widetilde\chi_0|\partial_y u|^2\frac{2}{y}\right|+\int_\R |\partial_y\widetilde\chi_0|\left(|u_t\bar u|+2|\partial_y u|^2+2|u|^6+2|u|^4+|\frac{dx_j}{dt}\partial_y u\bar u|\right)\\
\lesssim & \left(\frac{1}{\lambda_1}\right)^2.
\end{aligned}
\end{equation}

\subsubsection{Proof of \eqref{eq2.35}}
It remains to establish the global $H^3$ estimate \eqref{eq2.35}. We begin by differentiating $\|\nabla^3 u\|_{L^2(\R^3)}^2$ with respect to $t$:
\begin{equation}
\begin{aligned}
\frac{1}{2}\frac{d}{dt}\|\nabla^3 u\|_2^2=& \Re\left(\int_{\R^3} \nabla^2 u_t\nabla^2(|u|^4\bar u+|u|^2\bar u)\right)\\
\lesssim & Re\left(\int_{\R^3} \nabla^2 u_t\nabla^2(|u|^4\bar u)\right)\\
=& A_1+A_2+A_3,
\end{aligned}
\end{equation}
where
$$A_1=\frac{3}{2}\frac{d}{dt}\left(\int |\nabla^2 u|^2|u|^4\right)+\frac{d}{dt}\Re \left(\int (\nabla^2 u)^2|u|^2\bar u^2\right),$$
$$A_2=\sum\limits_{\substack{l_1+\cdots+l_5=2\\0\leq l_j\leq 1}}C_{l_1\cdots l_5}\Re\left(\int \nabla^2 u_t \nabla^{l_1}u\cdots \nabla^{l_5}\bar u\right),$$
$$A_3=-6\Re \left(\int |\nabla^2 u|^2|u|^2\bar u u_t\right)-\Re \left(\int (\nabla^2u)^2(3|u|^2\bar u \bar u_t+\bar u^3u_t)\right).$$
We estimate $A_1$, $A_2$ and $A_3$ separately. First we split each integral into two regions: $|x|\geq\frac{1}{4}$ part and $|x|\leq \frac{3}{8}$ part.
In the outer region, we exploit the one-dimensional Sobolev embedding $H^{\frac{1}{2}}\hookrightarrow L^\infty$ and interpolate between $|u|_{H^1}\lesssim \left(\frac{1}{\lambda_1}\right)$ and $|u|_{H^3}\lesssim \left(\frac{1}{\lambda_1}\right)^{3+\delta}$. In the inner region, we instead use the stronger bootstrap  hypothesis \eqref{eq2.24}. Specifically, for $A_1$, we have
\begin{equation*}
\begin{aligned}
\int_0^T |A_1|\,dt \lesssim & \int_{\R^3}|\nabla^2u|^2|u|^4\\
\leq & \int_{|x|\geq\frac{1}{4}}|\nabla^2u|^2|u|^4+\int_{|x|\leq \frac{3}{8}}|\nabla^u|^2|u|^4\\
\lesssim &\|u\|^3_{H^1(|x|\geq\frac{1}{4})}\|u\|_{H^3(|x|\geq\frac{1}{4})}+\|u\|_{H^{\frac{3}{2}}(|x|\leq \frac{3}{8})}^{\frac{4}{3}}\|u\|_{H^3(|x|\leq\frac{3}{8})}^{\frac{2}{3}}\|u\|^4_{H^{\frac{2}{3}^+}(|x|\leq \frac{3}{8})}\\
\lesssim & \left(\frac{1}{\lambda_1}\right)^{6+\delta}.
\end{aligned}
\end{equation*}
For $A_2$, we have
\begin{equation*}
\begin{aligned}
|A_2|\lesssim & \int_{\R^3}|\nabla u_t|(|\nabla^2u||\nabla u||u|^3+|\nabla u|^3|u|^2)\\
\lesssim & \left(\int_{|x|\geq\frac{1}{4}}+\int_{|x|\leq \frac{3}{8}}\right)\left((|\nabla^3u|+|\nabla u||u|^4)(|\nabla^2 u||\nabla u||u|^3+|\nabla u|^3|u|^2)\right)\\
\lesssim &\|u\|^{\frac{7}{4}}_{H^3(|x|\geq\frac{1}{4})}\|u\|_{H^1(|x|\geq\frac{1}{4})}^{\frac{11}{4}}+\left(\frac{1}{\lambda_1}\right)^{100\delta}\cdot\|u\|^{\frac{7}{3}}_{H^3(|x|\leq \frac{3}{8})}\\
\lesssim & \left(\frac{1}{\lambda_1}\right)^{8+\frac{7}{3}\delta}.
\end{aligned}
\end{equation*}
For $A_3$, we have
\begin{equation}
\begin{aligned}
|A_3|\lesssim &\int_{\R^3} |\nabla^2 u|^2|u|^3(|\nabla^2 u|+|u|^5)\\
\lesssim & \left(\int_{|x|\geq \frac{1}{4}}+\int_{|x|\leq \frac{3}{8}}\right)(|\nabla^2 u|^3|u|^3+|\nabla^2u|^2|u|^8)\\
\lesssim & \|u\|^{\frac{7}{4}}_{H^3(|x|\geq\frac{1}{4})}\|u\|^{\frac{11}{3}}_{H^1(|x|\geq\frac{1}{4})}+\left(\frac{1}{\lambda_1}\right)^{100\delta}\cdot \|u\|^2_{H^3(|x|\leq\frac{3}{8})}\\
\lesssim & \left(\frac{1}{\lambda_1}\right)^{8+\frac{7}{4}\delta}.
\end{aligned}
\end{equation}
Combining the estimates for $A_1$, $A_2$ and $A_3$, we obtain
$$\|\nabla^3 u\|^2_2\leq \int_0^T \left|\frac{d}{dt}(|\nabla^3 u|_2^2)\right|\,dt\lesssim \left(\frac{1}{\lambda_1}\right)^{6+\frac{7}{4}\delta^-}\leq \left(\frac{1}{\lambda_1}\right)^{6+\frac{9}{5}\delta}.$$
This establishes \eqref{eq2.35} and completes the proof.

\subsection{Proof of the main theorem}\label{sub6.2}
In this subsection, we  show that there exists a particular choice of initial data such that $T^+=T^{++}$ and the corresponding solution blows up at exactly $x_{1,\infty},\cdots,x_{m,\infty}$.

Fix $\lambda_{1,0}\in(0,\delta(\alpha))$ sufficiently small so that $[\frac{1}{2}\lambda_{1,0},\frac{3}{2}\lambda_{1,0}]\subseteq (0,\delta(\alpha))$. For each parameter vector $A=(\beta_2,\cdots,\beta_m,d_1,\cdots,d_m)\in [-\frac{1}{2}\lambda_{1,0},\frac{1}{2}\lambda_{1,0}]^{m-1}\times[-1,1]^m\triangleq\Omega$, let $u_A$ denote the solution with initial data $u_0(\lambda_{1,0},\lambda_{1,0}+\beta_2,\cdots,\lambda_{1,0}+\beta_m,x_{1,\infty}+d_1,\cdots,x_{m,\infty}+d_m)$ as constructed in Proposition \ref{ip}. Its modulation decomposition is given by
\begin{equation*}
u_A(t,r)=\left(\sum_{j=1}^m \dfrac{1}{\lambda_{j,A}(t)^{\frac{1}{2}}}\widetilde Q_{b_{j,A}(t)}\left(\frac{r-x_{j,A}(t)}{\lambda_{j,A}(t)}\right)e^{-i\gamma_{j,A}(t)}\right)+\widetilde u_A(t,r).
\end{equation*}
For each $A\in\Omega$, we again use $T_A^+$, $\widetilde T_A^+$, and $T_A^{++}$ to denote the corresponding maximal times defined above for $u_A$. More precisely, $T_A^{+}$ denotes the lifespan of $u_A$,
$$\widetilde T_A^+=\sup \{t\in [0,T_A^+):\forall \tau\in[0,t),\|u_A(t)-u_A(0)\|_{H^1(\R^3)}\leq \alpha_1\}$$
and
$$T_A^{++}=\sup \{t\in[0,\widetilde T_A^+):\frac{1}{100}\leq \frac{\lambda_{j,A}}{\lambda_{1,A}}(\tau)\leq 100,\;\forall \tau \in [0,t),\;\forall 2\leq j\leq m \}.$$
We now define a map $F:\Omega\to\R^{2m-1}$ by $F(A)=(y_{2,A},\cdots,y_{m,A},z_{1,A},\cdots,z_{m,A})$, where
\begin{equation*}
y_{j,A}=\lambda_{j,A}(T_A^{++})-\lambda_{1,A}(T_A^{++}),\; z_{k,A}=x_{k,A}(T_A^{++})-x_{k,\infty},\; \forall 2\leq j\leq m,\; \forall 1\leq k\leq m.
\end{equation*}

Since $\lambda_{j,A}$ is strictly decreasing on $[0,T_{A}^{++})$ and $\int_0^{T_A^{++}}|\frac{dx_{k,A}}{dt}|<\infty$, $\lambda_{j,A}(T_A^{++})$ and $x_{k,A}(T_A^{++})$ are both well defined.

To complete the proof of the main theorem, it therefore suffices to find $A\in\Omega$ such that $F(A)=O$. We achieve this by applying the following topological lemma.

\begin{lem}[Lemma 6.4 in \cite{Fan}]\label{lem4.4}
Assume $f:\Omega \to \R^n$ is a continuous map, where $\Omega\subseteq \R^n$ is a convex domain and $\partial \Omega$ is homeomorphic to $S^{n-1}$. Further assume $O\in \Omega$ and for any $y\in\partial \Omega$, $O\notin \{(1-\theta)y+\theta f(y):\theta\in[0,1]\}$. Then $O\in f(\bar\Omega)$.
\end{lem}

\subsubsection{Continuity of $F$}
We prove the continuity of $F$ in this subsection. First we establish a property about the ratio $\frac{\lambda_j}{\lambda_1}$, which will be used to prove the continuity of $T_A^{++}$ later.

\begin{lem}\label{lem4.3}
If there exists $t_0\in[0,T^{++})$ and $2\leq j\leq m$ such that $(\frac{\lambda_j}{\lambda_1})(t_0)\geq \frac{11}{10}$, then $\frac{d}{dt}(\frac{\lambda_j}{\lambda_1})(t_0)\geq 1$. Similarly, if there exists $t_1\in[0,T^{++})$ and $2\leq k\leq m$ such that $(\frac{\lambda_k}{\lambda_1})(t_1)\leq \frac{9}{10}$, then $\frac{d}{dt}(\frac{\lambda_k}{\lambda_1})(t_1)\leq -1$.
\end{lem}

\begin{proof}
Without loss of generality, we assume $(\frac{\lambda_j}{\lambda_1})(t_0)\geq \frac{11}{10}$. Then by \eqref{eq4.2}, we have
\begin{equation*}
\begin{aligned}
\frac{d}{dt}(\frac{\lambda_j}{\lambda_1})(t_0)&=\frac{\lambda_j}{\lambda_1}\left( (-\frac{1}{\lambda_1}\frac{d\lambda_1}{dt})-(-\frac{1}{\lambda_j}\frac{d\lambda_j}{dt})\right)\\
&\geq \frac{\lambda_j}{\lambda_1}\left(\dfrac{\pi(1-12a_2)}{\lambda_1^2\ln|\ln\lambda_1|}-\dfrac{\pi(1+12a_2)}{\lambda_j^2\ln|\ln\lambda_j|}\right)\\
&\geq\frac{11}{10}\dfrac{\pi(1+12a_2)}{\lambda_j^2\ln|\ln\lambda_j|}\left(\dfrac{1-12a_2}{1+12a_2}\dfrac{121}{100}\dfrac{\ln|\ln100+\ln\lambda_1|}{\ln|\ln\lambda_1|}-1\right).
\end{aligned}
\end{equation*}
Further choosing $\alpha$ small enough will end the proof.
\end{proof}
We next check the continuity of $T_A^{++}$ with respect to the initial data $A$.
\begin{lem}\label{lem4.5}
Assume $A^*\in \Omega$, then $\varliminf\limits_{A\to A^*}T_A^{++}\geq T_{A^*}^{++}$. If further assume $T_{A^*}^{++}<T_{A^*}^{+}$, then $\lim\limits_{A\to A^*} T_A^{++}=T_{A^*}^{++}$.
\end{lem}

\begin{proof}
We begin by proving the lower semicontinuity of $T_A^{++}$ at an arbitrary $A^*\in \Omega$. Fix $0<\epsilon\ll 1$, Lemma \ref{lem4.3} implies
\begin{equation}\label{eq4.11}
\frac{1}{100}+\epsilon\leq \dfrac{\lambda_{j,A^*}}{\lambda_{1,A^*}}(\tau)\leq 100-\epsilon,\quad \forall 0\leq \tau \leq T_{A^*}^{++}-\epsilon,\quad \forall 1\leq j\leq m.
\end{equation}
Set $\delta_0=\min\limits_{1\leq j\leq m}\lambda_{j,A^*}(T_{A^*}^{++}-\epsilon)>0$. By local well-posedness, there exists $\delta>0$ such that, whenever $B^* \in B_\delta(A^*)$, the following estimate holds:
\begin{equation*}
\sup_{\tau \in [0,T_{A^*}^{++}-\epsilon]}|\lambda_{j,B^*}(\tau)-\lambda_{j,A^*}(\tau)|\leq \min\{\frac{\delta_0^2\epsilon}{100},\frac{\delta_0}{2}\},\quad \forall 1\leq j \leq m.
\end{equation*}
Then for any $0\leq \tau \leq T_{A^*}^{++}-\epsilon$ and any $1\leq j \leq m$, we have
\begin{equation}\label{eq4.13}
\begin{aligned}
\left|\dfrac{\lambda_{j,B^*}}{\lambda_{1,B^*}}-\dfrac{\lambda_{j,A^*}}{\lambda_{1,A^*}}\right|(\tau)&=\left| \dfrac{1}{\lambda_{1,B^*}}(\lambda_{j,B^*}-\lambda_{j,A^*})+\dfrac{\lambda_{j,A^*}}{\lambda_{1,B^*}\lambda_{1,A^*}}(\lambda_{1,A^*}-\lambda_{1,B^\star})\right|(\tau)\\
&\leq \frac{2}{\delta_0}\cdot\frac{\delta_0^2\epsilon}{100}+\left(\frac{2}{\delta_0}\right)^2\frac{\delta_0^2\epsilon}{100}\\
&\leq \frac{\epsilon}{2}.
\end{aligned}
\end{equation}

Combining \eqref{eq4.11} and \eqref{eq4.13}, we find that $\frac{\lambda_{j,B^*}}{\lambda_{1,B^*}}$ remain within $[\frac{1}{100},100]$ on $[0,T_{A^*}^{++}-\epsilon]$. Consequently, $T_{B^*}^{++}\geq T_{A^*}^{++}-\epsilon$. Since $\epsilon>0$ is arbitrary, we obtain $\varliminf\limits_{A\to A^*}T_A^{++}\geq T_{A^*}^{++}$.

We now further assume $T_{A^*}^{++}<T_{A^*}^{+}$. First, we claim that $T_{A^*}^{++}<\widetilde T_{A^*}^{+}$. Indeed, if $T_{A^*}^{++}=\widetilde T_{A^*}^+ <T_{A^*}^+$, the bootstrap estimate \eqref{eq2.28} remains valid throughout $[0,T_{A^*}^{++})=[0,\widetilde T_{A^*}^+)$. By choosing $\alpha$ sufficiently small, this estimate ensures that the solution remains close enough to $u_0$ in $H^1$, contradicting the definition of $\widetilde T_{A^*}^+$. Hence $T_{A^*}^{++}<\widetilde T_{A^*}^{+}\leq T_{A^*}^+$. Fix $0< \epsilon < \widetilde T_{A^*}^{+}-T_{A^*}^{++}$. By the definition of $T_{A^*}^{++}$, there exists a time $T\in(T_{A^*}^{++},T_{A^*}^{++}+\epsilon ]$ such that at least one scale ratio $\frac{\lambda_{j,A^\star}}{\lambda_{1,A^*}}(T)$ has left the interval $[\frac{1}{100},100]$. Without loss of generality, suppose that
$$\dfrac{\lambda_{j,A^\star}}{\lambda_{1,A^*}}(T)=100+\delta_1>100$$
Set $\delta_2=\min\limits_{1\leq j\leq m}\lambda_{j,A^*}(T)>0$. Similarly, for $B^*$ close enough to $A^*$, we have
$$\sup_{\tau \in [0,T]}|\lambda_{j,B^*}(\tau)-\lambda_{j,A^*}(\tau)|\leq \min\{\frac{\delta_2}{2},\frac{\delta_1\delta_2^2}{100}\},\quad \forall 1\leq j \leq m.$$
Then
$$\left|\dfrac{\lambda_{j,B^*}}{\lambda_{1,B^*}}-\dfrac{\lambda_{j,A^*}}{\lambda_{1,A^*}}\right|(\tau)\leq \frac{2}{\delta_2}\cdot \frac{\delta_1\delta_2^2}{100}+\left(\frac{2}{\delta_2}\right)^2\frac{\delta_1\delta_2^2}{100}\leq \frac{\delta_1}{2}.$$
The ratio for $B^*$ therefore also exits the interval $[\frac{1}{100},100]$ before $T$, so that $T_{B^*}^{++}\leq T \leq T_{A^*}^{++}+\epsilon$, which completes the proof of this lemma.
\end{proof}

We can now establish the continuity of $F$. Clearly the continuity of $F$ is equivalent to the following lemma.

\begin{lem}\label{lem4.6}
The maps $A \mapsto \lambda_{j,A}(T_A^{++})$ and $A\mapsto x_{j,A}(T_A^{++})$ are continuous.
\end{lem}

\begin{proof}
Fix $A^*\in\Omega$. If $T_{A^*}^{++}< T_{A^*}^+$, the continuity follows directly from Lemma \ref{lem4.5}. It remains to consider the case $T_{A^*}^{++}= T_{A^*}^+$. In this case, each scale vanishes at the endpoint, that is 
$$\lambda_{j,A^*}^{++}=0, \quad \forall 1\leq j \leq m.$$
Given any $0<\epsilon \ll 1$, the continuity of $\lambda_{j,A^*}$ and $x_{j,A^*}$ with respect to $t$ allows us to choose $T<T_{A^*}^{++}$ close enough to $T_{A^*}^{++}$ such that
\begin{equation*}
\lambda_{j,A^*}(T)+|x_{j,A^*}(T)-x_{j,A^*}(T_{A^*}^{++})|\leq \epsilon,\quad \forall 1\leq j \leq m.
\end{equation*}
By Lemma \ref{lem4.5} and local well-poseness, for every $B^*$ close enough to $A^*$, we have $T\leq T_{B^*}^{++}$ and
\begin{equation*}
|\lambda_{j,B^*}(T)-\lambda_{j,A^*}(T)|+|x_{j,B^*}(T)-x_{j,A^*}(T)|\leq \epsilon,\quad \forall 1\leq j\leq m.
\end{equation*}
Since $\lambda_{j,B^*}$ is decreasing, the preceding estimates imply that
\begin{equation}\label{eq4.18}
0\leq \lambda_{j,B^*}(\tau)\leq \lambda_{j,B^*}(T)\leq |\lambda_{j,B^*}(T)-\lambda_{j,A^*}(T)|+\lambda_{j,A^*}(T)\leq 2\epsilon,\; \forall \tau\in[T,T_{B^*}^{++}).
\end{equation}
Using the preceding estimates and the modulation estimate for $\frac{dx_{j,B^*}}{dt}$, we have
\begin{equation}\label{eq4.19}
\begin{aligned}
&|x_{j,B^*}(T_{B^*}^{++})-x_{j,A^*}(T_{A^*}^{++})|\\
\leq& |x_{j,B^*}(T_{B^*}^{++})-x_{j,B^*}(T)|+|x_{j,B^*}(T)-x_{j,A^*}(T)|+|x_{j,A^*}(T)-x_{j,A^*}(T_{A^*}^{++})|\\
\leq& \int_T^{T_{B^*}^{++}} \left|\frac{dx_{j,B^*}}{dt}\right|\,dt +2\epsilon\\
\lesssim& \int_T^{T_{B^*}^{++}}\frac{1}{\lambda_{j,B^*}(t)}\,dt+2\epsilon \\
\leq & \lambda_{j,B^*}(T)^{0.5} \int_T^{T_{B^*}^{++}}\left(\frac{1}{\lambda_{j,B^*}(t)}\right)^{1.5}\,dt + 2\epsilon\\
\lesssim &(2\epsilon)^{0.5}+2\epsilon.
\end{aligned}
\end{equation}
The desired continuity then follows from \eqref{eq4.18} and \eqref{eq4.19}.
\end{proof}

\subsubsection{Proof of $O\in F(\Omega)$}
\begin{lem}For $F$ defined at the beginning of this section, we have $O\in F(\Omega)$.
\end{lem}

\begin{proof}
By Lemma \ref{lem4.4} and Lemma \ref{lem4.6}, it suffices to show that for every $A=(\beta_2,\cdots,\beta_m,d_1,\cdots,d_m)\in\partial \Omega$, $O \notin \{\theta A+(1-\theta)F(A):\theta\in[0,1]\}$. Since $A\in \partial \Omega$, at least one of the following holds:
$$|\beta_j|=\frac{1}{2}\lambda_{1,0}\quad\text{for some } j,\quad or\quad |d_k|=1\quad\text{for some } k.$$
We first consider the case $|\beta_j|=\frac{1}{2}\lambda_{1,0}$. Without loss of generality, we assume $\beta_2=\frac{1}{2}\lambda_{1,0}$. The two-sided log-log estimate in Lemma \ref{lem4.2} then gives
\begin{equation*}
\begin{aligned}
&(\lambda_{2,A}^2\ln|\ln \lambda_{2,A}|)(T_A^{++})-(\lambda_{1,A}^2 \ln|\ln \lambda_{1,A}|)(T_A^{++})\\
\geq & -2\pi(1+3a_3)T_A^{++}+(\lambda_{2,A}^2\ln|\ln \lambda_{2,A}|)(0)+2\pi (1-3a_3)T_A^{++}-(\lambda_{1,A}^2 \ln|\ln \lambda_{1,A}|)(0)\\
=& -12\pi a_3 T_A^{++}+\frac{9}{4}\left(\lambda_{1,A}^2\ln |\ln\frac{3}{2}+\ln\lambda_{1,A}|\right)(0)-(\lambda_{1,A}^2 \ln|\ln \lambda_{1,A}|)(0).
\end{aligned}
\end{equation*}
By choosing $\alpha$ small enough such that 
$$\frac{9}{4}\left(\lambda_{1,A}^2\ln |\ln\frac{3}{2}+\ln\lambda_{1,A}|\right)(0)\geq 2(\lambda_{1,A}^2 \ln|\ln \lambda_{1,A}|)(0),$$
we obtain
\begin{align*}
&(\lambda_{2,A}^2\ln|\ln \lambda_{2,A}|)(T_A^{++})-(\lambda_{1,A}^2 \ln|\ln \lambda_{1,A}|)(T_A^{++})\\
\geq &-12\pi a_3 T_A^{++}+(\lambda_{1,A}^2 \ln|\ln \lambda_{1,A}|)(0)\\
\geq& -12\pi a_3 T_A^{++}+(\lambda_{1,A}^2 \ln|\ln \lambda_{1,A}|)(T_A^{++})+2\pi (1-3a_3)T_A^{++}\\
\geq &2\pi T_A^{++}(1-9a_3)>0.
\end{align*}
Since function $f(x)=x^2\ln|\ln x|$ is increasing in $[0,\delta]$, the preceding inequality implies $y_{2,A}=\lambda_{2,A}(T_A^{++})-\lambda_{1,A}(T_A^{++})>0$. Together with $\beta_2=\frac{1}{2}\lambda_{1,0}>0$, we have
$$\theta \beta_2+(1-\theta)y_{2,A}>0,\quad \forall \theta\in [0,1].$$

It remains to consider the case $|d_k|=1$. Without loss of generality, we assume $d_1=1$. By bootstrap hypothesis \eqref{eq2.23}, we have $z_{2,A}=x_{2,A}(T_A^{++})-x_{2,\infty}\geq x_{2,A}(0)-x_{2,\infty}-|x_{2,A}(T_A^{++})-x_{2,A}(0)|\geq 1-\frac{1}{1000}>0$. Hence
$$\theta d_2+(1-\theta)z_{2,A}>0,\quad \forall \theta\in[0,1].$$
\end{proof}

\subsection{Exact log-log law}\label{sub6.3}
In this final subsection, we show that the solution constructed above also satisfies the exact log-log blow-up law.
\begin{lem}
For the solution constructed above, we have
$$\lim_{t\to T}\lambda_j\sqrt{\frac{\ln | \ln(T-t)|}{T-t}}=\sqrt{2\pi},\quad \forall 1\leq j\leq m,$$
where $T$ is the blow-up time.
\end{lem}

\begin{proof}
We first show that there exists $T_1<T$, such that for all $t\in [T_1,T)$, 
\begin{equation}\label{eq4.20}
e^{\frac{\pi(1-10a_1)}{b_j(t)}}\leq -\ln \lambda_j(t)\leq e^{\frac{\pi(1+10a_1)}{b_j(t)}},\quad\forall 1\leq j\leq m.
\end{equation}
Integrating the differential estimate \eqref{eq4.5} and using $\lambda_j(T)=0$, we obtain
$$\frac{1}{C}\sqrt{\frac{T-t}{\ln|\ln(T-t)|}}\leq \lambda_j(t)\leq C \sqrt{\frac{T-t}{\ln|\ln(T-t)|}},\quad \forall t\in[0,T),\quad\forall1\leq j\leq m. $$
Consequently, by taking $t$ sufficiently close to $T$, we have
\begin{equation}\label{eq4.21}
|\ln(T-t)|^{1-a_1}\leq-\ln \lambda_j(t)\leq |\ln(T-t)|^{1+a_1},\quad\forall1\leq j\leq m.
\end{equation}
Recall that the rescaled time is given by $s_j(t)=s_{j,0}+\int_0^t \frac{1}{\lambda_j^2}$, for $t$ close enough to $T$, we also have
$$\frac{1}{C}|\ln(T-t)|\ln|\ln(T-t)|\leq s_j(t)\leq C |\ln(T-t)|\ln|\ln(T-t)|,\quad\forall1\leq j\leq m.$$
Taking $t$ even close to $T$, the preceding estimates then yield
\begin{equation}\label{eq4.22}
|\ln(T-t)|^{1-a_1}\leq s_j(t)\leq |\ln(T-t)|^{1+a_1},\quad\forall1\leq j\leq m.
\end{equation}
Combining \eqref{eq4.21} and \eqref{eq4.22} with the bootstrap estimates for $b_j$ in \eqref{eq2.30}, we obtain
$$e^{\frac{\pi(1-4a_1)(1-a_1)}{b_j(1+a_1)}}\leq s_j^{\frac{1-a_1}{1+a_1}}\leq |\ln(T-t)|^{1-a_1}\leq -\ln \lambda_j,$$
$$-\ln \lambda_j\leq |\ln(T-t)|^{1+a_1}\leq s_j(t)^{\frac{1+a_1}{1-a_1}}\leq e^{\frac{\pi(1+4a_1)(1+a_1)}{b_j(1-a_1)}}.$$
Then \eqref{eq4.20} follows immediately.

We next revisit the proofs of  Lemma \ref{lemma4.1} and Lemma \ref{lem4.2}, replacing the bootstrap hypothesis \eqref{eq2.21} with the sharper estimate \eqref{eq4.20}. The same arguments then yield the improved differential bound
\begin{equation}\label{eq4.23}
-2\pi(1+30a_1)\leq \frac{d}{dt}(\lambda_j^2\ln|\ln\lambda_j|)\leq -2\pi(1-30a_1)
\end{equation}
for $t$ close enough to $T$.

Note that $a_1=C_0\eta\to 0$ as $\eta\to 0$. Moreover, both $b_j$ and $\|\epsilon_j\|_{H^1}$ vanish as $t\to T$. Thus, for any sufficient small $\widetilde \eta<\eta$, we can choose our initial time $t_0$ close enough to $T$ such that $\sum\limits_{j=1}^{m}b_j(t_0)+|\epsilon_j(t_0)|_{H^1}<\alpha^*(\widetilde \eta)$. 
Starting from this new initial time, we can repeat the proof of Lemma \ref{lem2.1}, with minor adjustments to the universal constants in the initial-data conditions. We may then repeat the argument leading to \eqref{eq4.23}, with $\widetilde\eta$ in place of $\eta$ to obtain a sharper differential estimate. Integrating these differential estimates and letting $\widetilde\eta\to0^+$ yields the exact log-log blow-up law.

\end{proof}

\bibliographystyle{amsplain}
\bibliography{ref}

\end{document}